\documentclass[11pt]{amsart}
\usepackage[margin=29mm]{geometry}
\usepackage{amsmath,amssymb,mathtools,microtype}
\usepackage[colorlinks=true,linkcolor=blue,citecolor=blue,urlcolor=blue]{hyperref}
\newcommand{\mcomma}{\,\text{,}}
\newcommand{\mdot}{\,\text{.}}
\newtheorem{theorem}{Theorem}[section]
\newtheorem{proposition}[theorem]{Proposition}
\newtheorem{lemma}[theorem]{Lemma}
\newtheorem{corollary}[theorem]{Corollary}
\theoremstyle{definition}
\newtheorem{definition}[theorem]{Definition}
\theoremstyle{remark}
\newtheorem{remark}[theorem]{Remark}
\newtheorem{example}[theorem]{Example}

\title[Quaternionic Value Distribution Theory]{Quaternionic Value Distribution Theory and Logarithmic Derivatives}

\author[P.-C. Hu]{Pei-Chu Hu}
\address{School of Mathematics, Shandong University, Jinan 250100, China}
\email{pchu@sdu.edu.cn}
\author[Y. Luan]{Yongzhi Luan}
\address{School of Mathematics, Shandong University, Jinan 250100, China}
\email{luanyongzhi@email.sdu.edu.cn}


\date{\today}

\begin{document}
\begin{abstract}
Let $f$ be a nonconstant meromorphic slice function on $\mathbb H$, and let
$s_+$ and $s_-$ be the maximum and minimum of $|f|$ on a regular conjugacy
sphere. We bound the proximity of each regular logarithmic derivative,
$f'*f^{-*}$ and $f^{-*}*f'$, by half the circular mean of
$\log(s_+/s_-)$ plus $O_f(\log(2+T_f(r))+\log r)$, where $T_f$ is the
sum of the proximity of $f$ and its integrated pole count. The coefficient
$1/2$ is sharp for each order of multiplication. If $f$ maps a nonempty
pole-free open real interval into a real linear plane through the origin,
the logarithmic error bounds both proximities. These estimates hold
outside sets of radii of finite linear measure. We construct an entire
function whose real-axis image lies in an affine plane missing the
origin and whose two proximities grow linearly in $r$.

For a finite target $a$, we express the first main identity in terms of
the extrema of $|f-a|$ and their local orders. For the symmetrization
$(f-a)^s$, radial differentiation of the surface mean gives the circular
Jensen mean on annuli free of zeros and poles. At each positive zero or
pole radius, the transformed mean tends to the circular mean from both sides. We use Cartan's theorem to obtain a second main inequality with
truncated multiplicities. General position of the targets can be tested
by their squared distances from $f$ on a real interval.
\end{abstract}
\maketitle

\tableofcontents

\newpage

\section{Introduction}
Let
$\mathbb H=\mathbb R+\mathbb R i+\mathbb R j+\mathbb R k$ denote the
quaternion division algebra with Euclidean norm $|\cdot|$. Its
imaginary units form the two-sphere
$\mathbb S=\{I\in\mathbb H:I^2=-1\}
=\{I\in\mathbb R i+\mathbb R j+\mathbb R k:|I|=1\}$.
Each $I\in\mathbb S$ determines a complex slice
$\mathbb C_I=\mathbb R+I\mathbb R$.
The conjugacy sphere through $x+Iy$ is $x+y\mathbb S$, which reduces
to $\{x\}$ when $y=0$.

Throughout this paper, a \textbf{meromorphic function on $\mathbb H$} is a
left slice regular function $f:\Omega_f\to\mathbb H$ whose domain
is the complement of a locally finite union of conjugacy spheres. On
each slice the omitted points are poles or removable singularities.
We take $\Omega_f$ to be the maximal such domain of slice regularity
(Definition~\ref{def:slice-meromorphic}). Stoppato calls
such functions \textbf{semiregular} \cite[Definition~6.6]{StoppatoSingularities}.
For $z=x+\mathrm i y\in\mathbb C$, put $S_z=x+y\mathbb S$.
The restriction of $f$ to one slice determines a unique meromorphic stem
$F$ with values in $\mathbb H_{\mathbb C}=\mathbb H\otimes_{\mathbb R}\mathbb C$
(Lemma~\ref{lem:stem-correspondence}). On each sphere $S_z\subset\Omega_f$ we have
\[
 F(z)=A(z)+\mathrm i B(z),\qquad f(x+Iy)=A(z)+I B(z)\quad(I\in\mathbb S),
\]
where $A(z),B(z)\in\mathbb H$ and $\mathrm i$ is the central imaginary unit.
We identify $a\in\mathbb H$ with $a\otimes1\in\mathbb H_{\mathbb C}$, so
the constant stem $z\mapsto a$ induces the constant function $a$.

Altavilla and Bisi \cite[Theorem~3.3\,(i)]{AltavillaBisi} and
Perotti \cite[Theorems~2.1--2.2]{Perotti2020} proved Jensen formulas
with surface means on the three-dimensional spheres $|q|=r$.
Ammar \cite[Theorem~6.1]{Ammar2026} proved a first main theorem
with a surface proximity mean and a harmonic remainder.

Let $f$ be nonconstant. Comparing the values at $x\pm Iy$, we see that
$f(q)=a$ holds throughout a regular nonreal sphere $S_z$ precisely when
$A(z)=a$ and $B(z)=0$, or equivalently $F(z)=a$. In all other cases it has at most one
solution on $S_z$ (Lemma~\ref{lem:sphere-extrema}). We have $S_{\bar z}=S_z$
and $|q|=|z|$ for $q\in S_z$. Write $s_+(f;z)$ and $s_-(f;z)$ for the
maximum and minimum of $|f|$ on $S_z\subset\Omega_f$.
With $\log^+u=\log\max\{1,u\}$ the
\textbf{proximity function} for $r\ge1$ is
\[
 m(r,f)=\frac1{4\pi}\int_0^{2\pi}
 \bigl(\log^+s_+(f;re^{\mathrm i\theta})
       +\log^+s_-(f;re^{\mathrm i\theta})\bigr)\,d\theta\mdot
\]
For a finite target $a$, the \textbf{proximity to $a$},
$m(r,a;f)$, is the same integral with the two extrema
replaced by $1/s_\pm(f-a;re^{\mathrm i\theta})$. By
Definition~\ref{def:effective-counts}, the integrand has at most
logarithmic singularities at the finitely many pole or target angles.
The integral therefore exists at these radii as well.

To count a finite target $a$, we take the local orders of $s_\pm(f-a;z)$
at each parameter $w$. Their positive parts sum to the effective
multiplicity of $a$. Their negative parts, taken in absolute value, sum
to the pole multiplicity, which is independent of $a$
(Definition~\ref{def:effective-counts}). Both multiplicities can be
positive on the same sphere
(Remark~\ref{rem:meromorphic-count-meaning}). Let $n(t,a;f)$ count
these multiplicities over $|w|\le t$, with $a=\infty$ for poles and
half weight per parameter. A nonreal sphere has two conjugate parameters,
and a real point has two equal orders. The integrated count and
characteristic are
\[
 N(r,a;f)=n(0,a;f)\log r+
 \int_0^r\frac{n(t,a;f)-n(0,a;f)}{t}\,dt\mcomma\qquad
 T_f(r)=m(r,f)+N(r,\infty;f)\mdot
\]

For $a\in\mathbb H$ let $v_a$ be the leading Laurent coefficient of
$f(x)-a$ at $0$ on the real axis. The \textbf{first main theorem}
(Theorem~\ref{thm:meromorphic-first-main}) gives, for every $r\ge1$,
\[
 N(r,a;f)+m(r,a;f)
   =T_{f-a}(r)-\log|v_a|
   =T_f(r)+O_{f,a}(1)\mdot
\]
The exact equality is a special case of Olavi Nevanlinna's matrix
inversion formula \cite[Theorem~3.1]{ONevanlinna2000} with our half-weight
normalization. The proximity to $a$ equals $m(r,(f-a)^{-*})$,
where $(f-a)^{-*}$ denotes the regular reciprocal
(Definition~\ref{def:regular-operations}). The bounded error follows
from $|T_{f-a}-T_f|\le\log(1+|a|)$. We also prove a sum estimate
and invariance up to $O(1)$ under the two nondegenerate regular fractional transformations
(Proposition~\ref{prop:sum-characteristic} and Corollary~\ref{cor:regular-fractional-characteristic}).
The example $f*f\equiv-1$ with $T_f(r)=r/\pi$ shows why a general degree
formula fails for regular powers.

For the symmetrization of $f-a$, Bisi and Winkelmann
\cite[Remark~8.9]{BWHarmonicity} give a circular Jensen formula when
$f-a$ has no zero or pole at the centre or on the boundary.
On an annulus free of zeros and poles of the symmetrization, we
apply $1-\tfrac14(r\partial_r)^2$ to the surface mean of its
logarithmic modulus and obtain the circular mean
(Proposition~\ref{prop:jensen-radial-transform}). If the symmetrization
has a zero or pole of modulus $R>0$, the transformed mean tends to
the circular mean at $R$ through regular radii on either side.

For a complex meromorphic function $h\not\equiv0$, the logarithmic
derivative lemma bounds $m(r,h'/h)$ by a logarithmic error
\cite[Theorem~2.3.3 and the subsequent Remark~1]{Laine1993}.
For $f$, let $f'$ be the slice derivative and $*$ the regular product.
The two regular logarithmic derivatives of $f$ are $f'*f^{-*}$ and
$f^{-*}*f'$. In Theorem~\ref{thm:regular-ldl-eccentricity} we
bound the proximity of each by half the circular mean of $\log(s_+/s_-)$
plus $O_f(\log(2+T_f(r))+\log r)$. The factor $1/2$ is
sharp for either order, even for entire $f$ with symmetrization $1$.
With the same logarithmic remainder, the optimal universal coefficient
of $T_f(r)$ alone is $2$ for either order.
If $f(J)$ lies in a fixed real linear plane through the origin for some
nonempty pole-free open real interval $J$, the logarithmic error alone
suffices (Proposition~\ref{prop:fixed-real-plane-ldl}). These estimates
hold for $r\ge1$ outside sets of finite linear measure.

For the \textbf{second main theorem} put $D_a(x)=|f(x)-a|^2$ on a
nonempty pole-free open real interval $J$ and set
$d+1=\dim_{\mathbb R}\operatorname{span}\{D_a:a\in\mathbb H\}$.
The projective span of the quadratic lift of $f$ has dimension $d$.
The possible values are $2,3,4,5$, according to the linear relations
among the constant function, the four stem components and their sum
of squares (Proposition~\ref{prop:span-dimension}). Let $b_1,\ldots,b_t$
be $t\ge d+2$ finite targets. They are in general position for $f$
if every $d+1$ of the functions $D_{b_1},\ldots,D_{b_t}$ are linearly
independent over $\mathbb R$ on $J$. Under this condition,
Theorem~\ref{thm:meromorphic-second-main} gives
\[
 (t-d-1)T_f(r)\le\sum_{\ell=1}^t N_{b_\ell}^{[d]}(r)
   +O_{f,b_1,\ldots,b_t}\bigl(\log(2+T_f(r))+\log r\bigr)\mdot
\]
Here $r\ge2$ lies outside a set of finite linear measure. In
$N_b^{[d]}(r)$ a parameter of effective multiplicity $s$ has weight
$\tfrac12\min\{s,d\}$. We apply Cartan's theorem in the projective span
of the quadratic lift. When the targets include $\infty$, we include
$D_\infty=1$ in the same independence test. In particular, if $f$ is
entire and $b_1,\ldots,b_{d+1},\infty$ are in general position for $f$,
then $f$ assumes at least one of these $d+1$ finite values
(Corollary~\ref{cor:point-target-picard}).

\section{Stem representation and effective multiplicities}
\label{sec:meromorphic-stems}

\begin{definition}\label{def:slice-meromorphic}
Let $\Omega\subseteq\mathbb H$ be the complement of a locally finite
union of conjugacy spheres. A $C^1$ function $f:\Omega\to\mathbb H$
is \textbf{left slice regular} if, for every $I\in\mathbb S$,
its restriction $f_I$ to $\Omega\cap\mathbb C_I$ satisfies
\[
 (\partial_x+I\partial_y)f_I(x+Iy)=0\mdot
\]
It is \textbf{meromorphic on $\mathbb H$} if it is left slice regular
on $\Omega$ and, for each $p\in\mathbb C_I\setminus\Omega$ on each slice,
$(q-p)^s f_I(q)$ extends holomorphically across $p$ for some integer
$s\ge0$. Write $\Omega_f$ for the largest open union of conjugacy
spheres to which $f$ extends slice regularly. We call $f$
\textbf{entire slice regular} if $\Omega_f=\mathbb H$.
\end{definition}

In the quaternionic basis $(e_0,e_1,e_2,e_3)=(1,i,j,k)$ we have
$i^2=j^2=k^2=-1$ and
$ij=-ji=k$, $jk=-kj=i$, $ki=-ik=j$. For $q=\sum_{\ell=0}^3q_\ell e_\ell$ with
real coefficients, $\bar q=q_0-\sum_{\ell=1}^3q_\ell e_\ell$ and
$|q|^2=q\bar q=\sum_{\ell=0}^3q_\ell^2$. In the complexified algebra
$\mathbb H_{\mathbb C}=\mathbb H\otimes_{\mathbb R}\mathbb C$,
the complex scalars commute with each $e_\ell$.

\begin{definition}\label{def:meromorphic-stem}
A \textbf{meromorphic stem} is a map
$F=\sum_{\ell=0}^3F_\ell e_\ell:\mathbb C\setminus P_F\to\mathbb H_{\mathbb C}$.
Its scalar components are meromorphic on $\mathbb C$ and satisfy
$F_\ell(\bar z)=\overline{F_\ell(z)}$ wherever finite. The union
$P_F=\bigcup_{\ell=0}^3\operatorname{Poles}(F_\ell)$ is
locally finite and invariant under complex conjugation.
For $z=x+\mathrm i y\notin P_F$ write $F(z)=A(z)+\mathrm i B(z)$, with
\[
 A(z)=\sum_{\ell=0}^3(\operatorname{Re}F_\ell(z))e_\ell,\qquad
 B(z)=\sum_{\ell=0}^3(\operatorname{Im}F_\ell(z))e_\ell .
\]
The \textbf{induced slice function} $f=\mathcal I(F)$ on $S_z$ is given by
\begin{equation}\label{eq:stem-to-slice}
 f(x+Iy)=A(z)+I B(z)\qquad(I\in\mathbb S)\mdot
\end{equation}
\end{definition}

For the stem construction and its representation formula, see Ghiloni
and Perotti \cite[Definitions~5 and~8, Proposition~6]{GP2011}.
Stoppato gives the quaternionic formula in
\cite[Theorem~1.10]{StoppatoSingularities}. We include the proof for
meromorphic functions to identify their maximal domains.

\begin{lemma}\label{lem:stem-correspondence}
Formula~\eqref{eq:stem-to-slice} gives a bijection between meromorphic
stems and meromorphic functions on $\mathbb H$ taken on their maximal
domains. To recover $F$ on a regular sphere, fix $I\in\mathbb S$ and
put $u(x,y)=f(x+Iy)$, $v(x,y)=f(x-Iy)$. Then
\begin{equation}\label{eq:slice-to-stem}
 A(z)=\tfrac12(u+v)\mcomma\qquad B(z)=-\tfrac I2(u-v)\mdot
\end{equation}
\end{lemma}
\begin{proof}
Given $f$, fix $I$. An inducing stem satisfies $u=A+IB$ and
$v=A-IB$ by \eqref{eq:stem-to-slice} with $I$ and $-I$ at the same
$z=x+\mathrm i y$. Solving for $A,B$ gives \eqref{eq:slice-to-stem},
with $I$ on the left. We now use these formulas to construct the stem.
The slice equation gives $u_x=-Iu_y$.
Since $v(x,y)=u(x,-y)$, we have $v_x(x,y)=u_x(x,-y)$ and
$v_y(x,y)=-u_y(x,-y)$, so $v_x=Iv_y$. Hence
\[
 A_x=-\tfrac I2(u_y-v_y)=B_y\mcomma\qquad
 B_x=-\tfrac12(u_y+v_y)=-A_y\mdot
\]
In the real basis $(e_\ell)$ these equations give
$(A_\ell)_x=(B_\ell)_y$ and $(B_\ell)_x=-(A_\ell)_y$.
Thus each $F_\ell=A_\ell+\mathrm i B_\ell$ is holomorphic off the
omitted parameters. The evenness of $A$ and oddness of $B$ in $y$
give the stem symmetry.
On every slice $\mathbb C_J$ we also have
$(\partial_x+J\partial_y)(A+JB)=(A_x-B_y)+J(B_x+A_y)=0$.
Since $A(x)=f(x)$ and $B(x)=0$ on the regular real axis, the identity
theorem gives $f(x+Jy)=A(z)+JB(z)$ on $\Omega\cap\mathbb C_J$,
a plane with a locally finite set removed and hence connected.
At an omitted parameter $w$, we use the pole bounds on the fixed slice
at the points corresponding to $w,\bar w$. They give
$u,v=O(|z-w|^{-s})$ for a common $s\ge0$. By \eqref{eq:slice-to-stem}
each component extends meromorphically across $w$.

Conversely, given a stem, we use the evenness of $A$ and oddness of $B$
to see that \eqref{eq:stem-to-slice} is single-valued. The induced
function $f$ is smooth off the real axis wherever $F$ is regular. At a
regular real point $x_0$ the Taylor coefficients $a_n$ of $F$ lie in $\mathbb H$,
so $f(q)=\sum_{n\ge0}(q-x_0)^n a_n$ near $x_0$. The slice equation above
gives left slice regularity. A pole bound for $F$ makes
$(q-p)^s f_I(q)$ bounded near each corresponding slice point $p$
for some $s\ge0$, so the removable singularity theorem applies.
By \eqref{eq:stem-to-slice} and
\eqref{eq:slice-to-stem}, $S_w\subset\Omega_f$ exactly when
$w\notin P_F$. Thus $\Sigma_f:=\mathbb H\setminus\Omega_f
=\bigcup_{w\in P_F}S_w$.
\end{proof}

Unless otherwise specified, $f$ is nonconstant. We extend quaternionic
conjugation by complex linearity to $\mathbb H_{\mathbb C}$ and denote
the extension by $c$. Thus
\[
 F^c=\sum_{\ell=0}^3 F_\ell\bar e_\ell=\bar A+\mathrm i\bar B\mdot
\]
Here $\bar A,\bar B$ are quaternionic conjugates. The
\textbf{regular conjugate} of $f$ is $f^c=\mathcal I(F^c)$
\cite[Definition~11]{GP2011}. We use the matrix representation
\begin{equation}\label{eq:complex-matrix}
 M=\mathcal R(F)=
 \begin{pmatrix}F_0+\mathrm iF_1&F_2+\mathrm iF_3\\
                -F_2+\mathrm iF_3&F_0-\mathrm iF_1\end{pmatrix}\mdot
\end{equation}
By the multiplication rules for the basis elements, $\mathcal R$ is an algebra isomorphism
$\mathbb H_{\mathbb C}\simeq M_2(\mathbb C)$.
Write $\|F(z)\|^2=\sum_{\ell=0}^3|F_\ell(z)|^2$ at each regular parameter.

For $a=\sum_{\ell=0}^3a_\ell e_\ell\in\mathbb H$, the constant stem
$z\mapsto a$ gives $f-a=\mathcal I(F-a)$, with matrix
$M_a=\mathcal R(F-a)=M-\mathcal R(a)$.
The conjugate $(F-a)^c=F^c-\bar a$ corresponds to the adjugate of $M_a$.
Hence both $(F-a)(F-a)^c$ and $(F-a)^c(F-a)$ equal the scalar stem
\[
 Q_a:=\det M_a=\sum_{\ell=0}^3(F_\ell-a_\ell)^2\mdot
\]

\begin{lemma}\label{lem:sphere-extrema}
At a regular point $z=x+\mathrm i y$, the largest and smallest
values $s_+(f;z),s_-(f;z)$ of $|f(x+Iy)|$, $I\in\mathbb S$, are the
singular values of $M(z)$. In particular,
\[
 s_\pm^2=|A|^2+|B|^2\pm2|\operatorname{Im}(A\overline B)|\mcomma
 \qquad s_+s_-=|Q_0|\mcomma\qquad
 s_+^2+s_-^2=2\|F\|^2\mdot
\]
The same statements hold for $f-a$ and $M_a$. For $z\notin P_F$ we have
\[
 \begin{aligned}
  f(q)=a \text{ for some } q\in S_z
       &\quad\Longleftrightarrow\quad Q_a(z)=0,\\
  f(q)=a \text{ for every } q\in S_z
       &\quad\Longleftrightarrow\quad F(z)=a\mdot
 \end{aligned}
\]
\end{lemma}
\begin{proof}
We take the maximum and minimum in
$|A+IB|^2=|A|^2+|B|^2-2\operatorname{Re}(A\overline B I)$ as
$I$ varies over $\mathbb S$. Since
$Q_0=|A|^2-|B|^2+2\mathrm i\operatorname{Re}(A\overline B)$, we obtain
\[
 s_+^2+s_-^2=\operatorname{tr}(M^*M)\mcomma\qquad
 s_+^2s_-^2=|Q_0|^2=\det(M^*M)\mdot
\]
Thus $s_+^2,s_-^2$ are the eigenvalues of $M^*M$, so the sphere
extrema are the singular values of $M(z)$. For $f-a$, the minimum
vanishes exactly when $\det M_a=0$. The maximum vanishes
exactly when $M_a=0$, or equivalently $F(z)=a$. When $B(z)\ne0$,
the only possible direction is $I=(a-A(z))B(z)^{-1}$, and it gives
a solution precisely when $I\in\mathbb S$. For the zero criterion
in terms of the quadratic form, see Mongodi
\cite[Corollary~3.4 and Proposition~4.1]{Mongodi} and Bisi and
Winkelmann \cite[Proposition~2.2]{BW2020}.
\end{proof}

For example, $f(q)=q$ takes the value $i$ at $q=i$. Its stem $F(z)=z e_0$
never equals $i=e_1$, while $Q_i(z)=z^2+1$ vanishes at $z=\pm\mathrm i$.
On a pole-free open real interval $J$, each $F_\ell(x)$ is real by the
stem symmetry. Thus $B(x)=0$, $F(x)=f(x)$ and
\[
 Q_a(x)=\sum_{\ell=0}^3(F_\ell(x)-a_\ell)^2=|f(x)-a|^2 \qquad(x\in J)\mdot
\]
If $Q_a\equiv0$, each $F_\ell$ equals $a_\ell$ on $J$ and hence
identically by the identity theorem. The converse is immediate.
Thus $Q_a\equiv0$ exactly when $f\equiv a$, and otherwise $M_a$
has a meromorphic inverse.

We use the local orders of $M_a$ to count zeros and poles separately.
Write $u^+=\max\{u,0\}$.

\begin{lemma}\label{lem:meromorphic-multiplicities}
Let $X$ be a meromorphic $2\times2$ matrix near $w_0$ with
$\det X\not\equiv0$. Set $b=\min_{u,v}\operatorname{ord}_{w_0}X_{u,v}$
and $t_X=\operatorname{ord}_{w_0}\det X$, taking
$\operatorname{ord}_{w_0}0=+\infty$. Then $t_X\ge2b$, and
holomorphically invertible matrices $U,V$ give
$UXV=\operatorname{diag}(w^b,w^{t_X-b})$, where $w=z-w_0$.
The pole and zero multiplicities of $X$ are, respectively,
\begin{align}
 p_{w_0}(X)&=\max\{0,-b,-t_X\}
       =(-b)^++(b-t_X)^+\mcomma\label{eq:meromorphic-pole-order}\\
 z_{w_0}(X)&=p_{w_0}(X)+t_X=b^++(t_X-b)^+
       =p_{w_0}(X^{-1})\mdot\label{eq:meromorphic-zero-order}
\end{align}
If $Y$ is holomorphic and $\det(X-Y)\not\equiv0$, then
\begin{equation}\label{eq:meromorphic-pole-shift}
 p_{w_0}(X-Y)=p_{w_0}(X)\mdot
\end{equation}
\end{lemma}
\begin{proof}
The holomorphic matrix $w^{-b}X$ has a unit entry at $w_0$ and
determinant order $t_X-2b\ge0$. By holomorphically invertible row and
column operations, we move the unit to the upper-left corner and clear
the other entries in its row and column. We absorb the diagonal units and restore the scalar
factor to obtain the Smith form with exponents $b\le t_X-b$.
Summing their negative parts gives \eqref{eq:meromorphic-pole-order},
and summing their positive parts gives \eqref{eq:meromorphic-zero-order}.
Inversion negates both exponents.

To prove \eqref{eq:meromorphic-pole-shift}, first suppose $b\ge0$. Then $X$ and $X-Y$
are holomorphic. If $b<0$, subtracting $Y$ preserves the least entry
order $b$, and expansion gives
$\operatorname{ord}_{w_0}(\det(X-Y)-\det X)\ge b$. When $t_X<b$ the
new determinant still has order $t_X$, so both pole multiplicities
are $-t_X$. When $t_X\ge b$ the new determinant order is at least $b$,
so both pole multiplicities are $-b$.
\end{proof}

\begin{definition}\label{def:effective-counts}
Let $a\in\mathbb H$ with $f\not\equiv a$. For $w_0\in\mathbb C$,
let $b\le c$ be the integer orders of the extrema of $|f-a|$ on nearby
regular spheres, given by
\[
 s_+(f-a;z)\asymp |z-w_0|^b\mcomma\qquad
 s_-(f-a;z)\asymp |z-w_0|^c\qquad(0<|z-w_0|\ll1)\mdot
\]
Here $\asymp$ allows fixed positive upper and lower factors. The
\textbf{effective zero and pole multiplicities} at $w_0$ are
\[
 \mathcal Z_a(w_0)=b^++c^+\mcomma\qquad
 p_{w_0}=(-b)^++(-c)^+\mdot
\]
These multiplicities define divisors $\mathcal Z_a$ and $p$, with
$p(w_0)=p_{w_0}$.
\end{definition}

To see that these orders exist, use
$s_+(f-a;z)=\|M_a(z)\|_{\rm op}$ from Lemma~\ref{lem:sphere-extrema}.
The invertible factors in the local diagonal form and their inverses
are bounded, so $s_+$ has the smaller exponent $b$. The product of
the two extrema is $|Q_a|$, giving $c=\operatorname{ord}_{w_0}Q_a-b$.
Both orders vanish off the poles of $F$ and the zeros of $Q_a$.
Equation~\eqref{eq:meromorphic-pole-shift} identifies $p_{w_0}$ with
$p_{w_0}(M)$ for every finite target $a$. These are the matrix
multiplicities of Olavi Nevanlinna
\cite[Definition~2.7 and Theorem~3.1]{ONevanlinna2000}.

\begin{definition}\label{def:regular-operations}
For $f=\mathcal I(F)$ and $g=\mathcal I(G)$, the \textbf{regular
product} is $f*g=\mathcal I(FG)$. The \textbf{symmetrization}
$(f-a)^s=(f-a)*(f-a)^c$ has scalar stem $Q_a$
\cite[Definitions~9 and~11]{GP2011}. If $f\not\equiv a$, the
\textbf{regular reciprocal} is
\[
 (f-a)^{-*}=\mathcal I\bigl((F-a)^{-1}\bigr)
            =\mathcal I\!\left(\frac{(F-a)^c}{Q_a}\right)\mdot
\]
\end{definition}
At $z\notin P_F$ with $Q_a(z)\ne0$, the quotient is the two-sided
inverse in $\mathbb H_{\mathbb C}$ and its matrix is $M_a^{-1}$.
It induces Stoppato's regular reciprocal there
\cite[Definition~4.1]{StoppatoSingularities}. The quotient extends as
a meromorphic stem, and the reciprocal is regular on precisely those
spheres where this stem is holomorphic. At a regular real $x$ with
$f(x)\ne a$, its value is $(f(x)-a)^{-1}$.

\begin{corollary}\label{cor:reciprocal-divisors}
For $f\not\equiv a$, the pole divisor of $(f-a)^{-*}$ is $\mathcal Z_a$,
and $\operatorname{div}Q_a=\mathcal Z_a-p$. In particular, the reciprocal
extends regularly across $S_w$ exactly when $\mathcal Z_a(w)=0$.
\end{corollary}
\begin{proof}
If $b\le c$ are the local orders of $M_a$ at $w$, the orders of its
inverse are $-c,-b$. Its pole multiplicity is therefore $c^++b^+$,
and its entries are holomorphic at $w$ precisely when this sum is zero.
The determinant has order $b+c=\mathcal Z_a(w)-p_w$.
\end{proof}

For example, $f(q)=(q+i)^{-*}=(q^2+1)^{-1}(q-i)$ has singular set
$\Sigma_f=\mathbb S$. On $\mathbb C_i\setminus\{\pm i\}$ it equals
$1/(q+i)$ and extends across $i$ on that slice. Along $q=i+\varepsilon j$,
with real $\varepsilon\to0$, the pointwise inverse $(q+i)^{-1}$ tends to
$(2i)^{-1}$, whereas $f(i+\varepsilon j)=-j/\varepsilon$ for
$\varepsilon\ne0$ \cite[Example~6.5]{StoppatoSingularities}.

\begin{remark}\label{rem:meromorphic-count-meaning}
Put $h=f-a$. At a real point $x$, let $s$ be the Laurent order of $h$ on the
real axis. Its leading coefficient is a nonzero quaternion and has
invertible matrix image, so $b=c=s$. Each real parameter is counted
with half weight, giving the usual zero order $s^+$ or pole order
$(-s)^+$.

For $w_0=x+\mathrm i y$ with $y>0$, put $S=S_{w_0}$ and
$\Delta_S(q)=(q-x)^2+y^2$. The two parameters $w_0,\bar w_0$ have the
same orders and each carries half weight. The least order of the
components of $F-a$ is $b$, since the four entries of $M_a$ and these
components are related by an invertible constant linear map. The
scalar polynomial $\Delta_S(z)$ has a simple zero at each parameter.
Consequently $h=\Delta_S^b g$, where $g$ extends regularly across
$S$ and $g|_S\not\equiv0$. The two local orders of the matrix of $g$ are
$0,n$, where $n=c-b$.

Each regular linear factor $q-t$ with $t\in S$ contributes one to $n$.
To extract such a factor, suppose $g(t)=0$ at $t=x+Iy$ and write
$g(x+Jy)=U+JV$ on $S$. Then
$U=-IV$. The stem of $(q-\bar t)*g$ at $w_0$ has value
$y(\mathrm i+I)(-I+\mathrm i)V=0$ and also vanishes at $\bar w_0$.
Division by $\Delta_S$ gives a regular $g_1$ with $g=(q-t)*g_1$.
The determinant order drops by one, so iteration gives $n$ linear
factors followed by a factor nonvanishing on $S$. An adjacent
conjugate pair would supply a central factor $\Delta_S$ in $g$,
contrary to $g|_S\not\equiv0$. Thus $n$ is the isolated multiplicity
in Stoppato's factorization
\cite[Theorem~3.11 and Definition~3.12]{StoppatoSingularities}.

On a regular sphere, $b\ge0$ and the total zero multiplicity is
$2b+n=b+c$, the sum of the spherical and isolated multiplicities
\cite[Definition~6.13 and Proposition~6.14]{GSS2022}. If $b>0$, the
whole sphere consists of zeros. If $b=0<n$, the direction of the
unique zero is $I=-UV^{-1}$. The functions $q-i$ and $q-j$ have
different zero directions and the same $Q_0=z^2+1$. The polynomials
$q^2+1$ and $P=(q-i)*(q-j)$ both give $Q_0=(z^2+1)^2$. The first
vanishes on $\mathbb S$. The second has a single zero at $i$ of
isolated multiplicity two and order one on $\mathbb C_i$
\cite[Examples~3.9--3.10]{StoppatoSingularities}.

A sphere belongs to $\Sigma_f$ precisely when $b=-s<0$. Since
$\Delta_S$ has simple zeros on each slice, the slice pole order is
$s$ at points where $g$ is nonzero, with at most one point of lower
order. The spherical pole order is $2s$
\cite[Theorems~7.6--7.7 and Remark~7.8]{StoppatoSingularities}. The effective
multiplicities of the sphere are $s+(s-n)^+$ for poles and $(n-s)^+$
for zeros. Both are positive in the example
$f=(q^2+1)^{-1}P$ of Bisi and Winkelmann
\cite[Section~3, Warning]{BWHarmonicity}. Here the orders at $\pm\mathrm i$
are $(-1,1)$ and $Q_0\equiv1$. The sphere
contributes one effective zero and one effective pole. The function
has no zeros on $\Omega_f$, and its extended value at $i$ on
$\mathbb C_i$ is $(2i)^{-1}(i-j)=(1+k)/2$.
\end{remark}

\begin{definition}\label{def:intrinsic}
A meromorphic slice function $f$ is \textbf{intrinsic}, or
\textbf{slice-preserving}, if its stem takes values in the central
copy $\mathbb C e_0$ wherever it is finite. Equivalently,
$f(\Omega_f\cap\mathbb C_I)\subseteq\mathbb C_I$ for every
$I\in\mathbb S$ \cite[p.~811]{AltavillaBisi}.
\end{definition}

\section{The characteristic and first main theorem}
\label{sec:first-main}

Fix $a\in\mathbb H$. The symmetrization $(f-a)^s=\mathcal I(Q_a)$ is
intrinsic, with $Q_a\not\equiv0$ since $f$ is nonconstant. If $S_w$
is omitted from $\Omega_f$ and $Q_a$ is holomorphic at $w$, the same
formula gives the regular extension across $S_w$.
If $Q_a(x+\mathrm i y)=u+\mathrm i v$ with $u,v\in\mathbb R$, then
$|(f-a)^s(x+Iy)|=|u+Iv|=|Q_a(x+\mathrm i y)|$ for every $I\in\mathbb S$.

For $r>0$ write $M_r\mathcal V=(2\pi)^{-1}\int_0^{2\pi}
\mathcal V(re^{\mathrm i t})\,dt$ when $\mathcal V$ is integrable on $|z|=r$.
With $dS_r$ denoting Euclidean surface area on $\{q\in\mathbb H:|q|=r\}$,
the three-sphere and circle means are
\[
 C_3(r)=\frac{1}{2\pi^2r^3}\int_{|q|=r}\log|(f-a)^s(q)|\,dS_r(q),
 \qquad C_1(r)=M_r\log|Q_a|\mdot
\]
The logarithmic singularities at zero and pole radii are integrable.

\begin{samepage}
\begin{proposition}[The surface and circular Jensen formulas]
\label{prop:jensen-radial-transform}
Put $\nu_w=\operatorname{ord}_w Q_a$. Near $0$ write $Q_a=z^{\nu_0}Q_{a,0}$
with $Q_{a,0}$ holomorphic and $c_a=Q_{a,0}(0)\ne0$.
For $r>0$ and $w\ne0$ set
\[
 K_r(w)=\log\frac r{|w|}+\frac{\operatorname{Re}(w^2)}{4r^2}
          -\frac{r^2}{4}\operatorname{Re}(w^{-2})\mdot
\]
Then
\begin{align}
 C_3(r)&=\log|c_a|+\nu_0\log r-\frac{r^2}{4}\operatorname{Re}\!\left[(\log Q_{a,0})''(0)\right]
           +\sum_{0<|w|<r}\nu_w K_r(w)\mcomma
                 \label{eq:symmetrized-surface-jensen}\\
 C_1(r)&=\log|c_a|+\nu_0\log r+\sum_{0<|w|<r}\nu_w\log\frac r{|w|}
       \mdot\label{eq:circular-jensen-sum}
\end{align}
On every annulus $r_1<|z|<r_2$ free of zeros and poles of $Q_a$, one has
\begin{equation}\label{eq:jensen-radial-transform}
 C_1(r)=\left(1-\tfrac14D_r^2\right)C_3(r)\mcomma\qquad D_r=r\,\frac{d}{dr}\mdot
\end{equation}
At a zero or pole radius $R>0$ of $Q_a$, the means $C_3,C_1$ are continuous
and
\[
 \lim_{r\to R^-}\bigl(1-\tfrac14D_r^2\bigr)C_3(r)
 =\lim_{r\to R^+}\bigl(1-\tfrac14D_r^2\bigr)C_3(r)=C_1(R).
\]
The identity also holds with the classical derivative at $R$ exactly
when the jump of $D_r C_3$ there is zero.
\end{proposition}
\end{samepage}
\begin{proof}
First suppose that $Q_a$ has no zero or pole on $|z|=r$. Parametrize
the three-sphere by $q=r(\cos t+I\sin t)$, $0<t<\pi$, $I\in\mathbb S$.
Since $dS_r=r^3\sin^2 t\,dt\,d\omega(I)$ and $\omega(\mathbb S)=4\pi$,
integration over $I$ gives the density $2\sin^2 t/\pi$ on $(0,\pi)$.
Using $|Q_a(\bar z)|=|Q_a(z)|$, we obtain
\[
 C_3(r)=\frac1{2\pi}\int_0^{2\pi}(1-\cos 2t)\log|Q_a(re^{\mathrm i t})|\,dt\mdot
\]
Thus $C_1(r)-C_3(r)$ is the second cosine mean of $\log|Q_a|$.
Factor $Q_a=z^{\nu_0}H\prod_{0<|w|<r}(1-z/w)^{\nu_w}$, with $H$
holomorphic and nonvanishing near the closed disk. Choose a holomorphic logarithm of $H$ on the disk. Its Taylor series
gives the circular and second cosine means of $\log|H|$
as $\log|c_a|$ and $r^2\operatorname{Re}[(\log H)''(0)]/4$, respectively,
where $(\log H)''(0)=(\log Q_{a,0})''(0)+\sum_w\nu_w/w^2$.
For $\log|1-z/w|=\log(r/|w|)+\log|1-w/z|$ the corresponding means are
$\log(r/|w|)$ and $-\operatorname{Re}(w^2)/(4r^2)$ by expansion in $w/z$.
On $|z|=r$, the logarithmic modulus of $z^{\nu_0}$ is the constant
$\nu_0\log r$. Its second cosine mean is zero, so this factor adds
$\nu_0\log r$ to both $C_1(r)$ and $C_3(r)$.

On a zero- and pole-free annulus the support of the sums is fixed.
Since $D_r^2 r^{\pm2}=4r^{\pm2}$ and $D_r^2\log r=0$, applying
$1-D_r^2/4$ to \eqref{eq:symmetrized-surface-jensen} gives \eqref{eq:circular-jensen-sum}.

For a boundary parameter $w=Re^{\mathrm i t_0}$, use
\[
 |re^{\mathrm i t}-w|^2=(r-R)^2+
        4rR\sin^2\!\bigl((t-t_0)/2\bigr)\mdot
\]
For $r$ near $R$ an integrable majorant for $\bigl|\log|re^{\mathrm i t}-w|\bigr|$
is a constant plus $|\log|\sin((t-t_0)/2)||$. After removing the finitely
many boundary factors $(z-w)^{\nu_w}$, the remaining logarithmic modulus is
continuous near the circle. Dominated convergence gives continuity of both
means at $R$. Both sums hold there since their boundary kernels vanish. The calculation
of the unweighted circular mean used no conjugation symmetry, so the circular
formula holds for any nonzero meromorphic function near the closed disk.

For $|w|=R$ put $u=\log(r/R)$ and $\alpha_w=\operatorname{Re}(w^2)/R^2$.
The term for $w$ is zero for $u\le0$ and equals $\nu_w k_w(u)$
for $u>0$, where $k_w(u)=u-\tfrac12\alpha_w\sinh(2u)$.
Since $D_r=d/du$, $k_w'(0)=1-\alpha_w$ and $k_w''(0)=0$, we have
\[
 (D_r C_3)(R+)-(D_r C_3)(R-)=\sum_{|w|=R}\nu_w(1-\alpha_w).
\]
All other terms are smooth near $R$, so $D_r^2 C_3$ has equal one-sided
limits. By \eqref{eq:jensen-radial-transform} and continuity of $C_1$,
the transformed mean tends to $C_1(R)$ from both sides. If the displayed
jump vanishes, the two smooth branches match through second order.
Otherwise $C_3$ has no first derivative at $R$. Real parameters have
$\alpha_w=1$ and contribute zero to the jump.
\end{proof}

For $f(q)=q^2+1$ and $a=0$, the orders at $\pm\mathrm i$ are two,
giving a jump of eight at $R=1$. If an effective zero and pole at $w$
have equal multiplicities, then $\nu_w=\mathcal Z_a(w)-p_w=0$ and
this parameter contributes nothing to either Jensen sum.

For $w=x+\mathrm i y$ with $y>0$, the pair $w,\bar w$ represents
one sphere $S_w$. Conjugation preserves both the order and the kernel,
so the pair contributes $\nu_w K_r(w)$ to $\tfrac12 C_3(r)$ and
$\nu_w\log(r/|w|)$ to $\tfrac12 C_1(r)$. At a real point the half
weight gives the usual signed Laurent order of $f-a$. If $q\in S_w$,
then $\operatorname{Re}(w^2)=2(\operatorname{Re}q)^2-|q|^2$ and
$\operatorname{Re}(w^{-2})=\operatorname{Re}(w^2)/|w|^4$.
Thus the surface kernel depends on the real part and the norm,
and the circular kernel depends only on the norm.

\begin{remark}
\label{rem:existing-jensen}
The Jensen formula of Altavilla and Bisi for $(f-a)^s$ gives the surface
mean $C_3(r)$ in \eqref{eq:symmetrized-surface-jensen}
\cite[Theorem~3.3\,(i)]{AltavillaBisi}. Their Corollaries~3.6 and~3.7
treat boundary zeros and poles and the factor at the origin, respectively.
Equation~\eqref{eq:circular-jensen-sum} is the classical circular Jensen
formula for $Q_a$. Bisi and Winkelmann \cite[Remark~8.9]{BWHarmonicity}
obtain it by averaging over slice circles of $(f-a)^s$ when $f-a$ has no zero or pole at
the centre or on the boundary. Equation~\eqref{eq:jensen-radial-transform}
recovers $C_1$ from $C_3$ by radial differentiation on regular annuli
and by one-sided limits at zero and pole radii.

For $f-a$ slice regular or semiregular near the closed ball, with no zero
or pole at the centre or on the boundary, Perotti's identity
\cite[(7)]{Perotti2020} gives $\tfrac12 C_3(r)$ as the sum of the two
boundary integrals in \cite[Theorems~2.1--2.2]{Perotti2020}.
On a regular nonreal sphere $S_w$ with $|w|<r$, our formula gives
$K_r(w)$ in this half mean per unit of total zero multiplicity.
Solving Perotti's printed formula for the mean gives $2K_r(w)$ per unit
in the nonreal zero sum \cite[discussion before Theorem~4.6 and Appendix~A]{Ammar2026}.
A sphere of pole order $2s$ occurs $s$ times in the printed pole sum
and contributes $-2sK_r(w)$. If the regular factor has isolated
multiplicity $n$, then $\operatorname{ord}_w Q_a=n-2s$ and the sphere's
net contribution to $\tfrac12 C_3(r)$ is $(n-2s)K_r(w)$
\cite[Definition~4.8]{Ammar2026}. In Perotti's example
$f(q)=(q^2+1)^{-1}(q+i)$ \cite[Remark~2.4]{Perotti2020}, $a=0$ and
$Q_0(z)=(1+z^2)^{-1}$. Here $n=s=1$, so for $r>1$ the sphere contributes
$-K_r(\mathrm i)$.
\end{remark}

For any fixed $R>0$, the functions $e^{z^2}$ and $e^{z-R^2/2}$ have the same surface
mean of their logarithmic moduli at $R$ and different circular
means. On an annulus the two modes $r^2,r^{-2}$ are in the kernel
of $1-D_r^2/4$. This operator also sends $r^3$ to $-5r^3/4$, so
surface inequalities require a separate argument. Individual surface
zero terms can have a negative weight, as $K_2(1)=\log 2-15/16<0$.

Symmetrization also occurs in the circular formula of Colombo,
Sabadini and Struppa \cite[Lemma~5.2 and the proof of Theorem~5.2]{CSS2016}.
For entire slice regular functions Mongodi \cite[Section~4]{Mongodi}
applies the scalar Jensen formula to the quadratic form of the stem.
Wang and Zhang
\cite[Theorem~1.1, p.~161]{WangZhangMahler} evaluate uniform surface
means for linear factors and for real polynomials.

For the first main theorem we write the circular Jensen formula in
terms of the integrated counting functions of $f$.

\begin{definition}\label{def:integrated-count}
Let $D$ be an effective locally finite divisor on $\mathbb C$ and
$n_D(t)=\sum_{|w|\le t}D(w)$. For $r\ge1$, its
\textbf{integrated counting function} has the sum representation
\begin{equation}\label{eq:hu-integrated-count}
 N_D(r)=D(0)\log r+\sum_{0<|w|<r}D(w)\log\frac r{|w|}\mdot
\end{equation}
This is the classical normalization
\cite[Chapter~I, Section~4, pages~13--14]{GoldbergOstrovskii2008}.
For a finite target $a$ take $D=\mathcal Z_a$, and for $\infty$ take
$D=p$. The \textbf{counting functions} $n(t,a;f)$ and $N(r,a;f)$
are then $\tfrac12 n_D(t)$ and $\tfrac12 N_D(r)$, respectively.
\end{definition}

For $0<|w|<r$, we write $\log(r/|w|)=\int_{|w|}^r dt/t$ and interchange
the finite sum and the integral. We get $\int_0^r(n_D(t)-D(0))\,dt/t$
for the noncentral part of \eqref{eq:hu-integrated-count}. Boundary
points carry zero weight. Adding the contribution $D(0)\log r$ at the
origin gives the integral formula in the introduction. For $r\ge1$ and
effective $D$ the counts are nonnegative. We extend $N_D$ by linearity
to signed locally finite divisors.

\begin{lemma}
\label{lem:determinant-jensen}
Let $h$ be a nonzero meromorphic function near the closed disk $|z|\le r$ with
leading Laurent term $c z^{\nu_0}$ at $0$. For $r\ge1$ the classical
Jensen formula gives
\begin{equation}\label{eq:scalar-jensen}
 M_r\log|h|=\log|c|+N_{\operatorname{div}h}(r)\mdot
\end{equation}
In particular, for $Q_a$ with leading coefficient $c_a$,
\begin{equation}\label{eq:determinant-jensen}
 \tfrac12 M_r\log|Q_a|
   =\tfrac12\log|c_a|+N(r,a;f)-N(r,\infty;f)\mdot
\end{equation}
\end{lemma}
\begin{proof}
To get \eqref{eq:scalar-jensen}, we write the circular sum
\eqref{eq:circular-jensen-sum} in the form \eqref{eq:hu-integrated-count},
including boundary zeros and poles. For the scalar formula see also
\cite[Chapter~I, Theorem~2.5]{GoldbergOstrovskii2008} and
\cite[Proposition~2.1.7]{Laine1993}. Since
$\operatorname{div}Q_a=\mathcal Z_a-p$, \eqref{eq:determinant-jensen}
follows by linearity.
\end{proof}

For a complex meromorphic function $h$ its proximity is
$m(r,h)=M_r\log^+|h|$. Its characteristic is
$T(r,h)=m(r,h)+N(r,\infty;h)$, where $N(r,\infty;h)$ counts the
ordinary poles with their orders using \eqref{eq:hu-integrated-count}.
We set $T(r,0)=0$. We use $m$ for both scalar and quaternionic
proximity. For scalar $h$ we write $T(r,h)$, and for a quaternionic
function $f$ we write $T_f(r)$.

\begin{definition}\label{def:quaternionic-characteristic}
For any meromorphic function $f$ on $\mathbb H$ and $r\ge1$, its
\textbf{proximity} and its \textbf{Nevanlinna characteristic} are
\begin{align}
 m(r,f)
   &=\tfrac12 M_r\bigl(\log^+s_+(f;z)+\log^+s_-(f;z)\bigr)\mcomma\label{eq:proximity-sv}\\
 T_f(r)&=m(r,f)+N(r,\infty;f)\mdot\label{eq:meromorphic-characteristic}
\end{align}
For $f\equiv0$ we set its pole count, proximity and characteristic equal to zero.
For $a\in\mathbb H$ with $f\not\equiv a$, its \textbf{proximity to $a$} is
\[
 m(r,a;f)=\tfrac12 M_r\left(
 \log^+\frac1{s_+(f-a;z)}+\log^+\frac1{s_-(f-a;z)}\right)\mdot
\]
\end{definition}

Since $M_r$ includes the factor $1/(2\pi)$, \eqref{eq:proximity-sv}
is the integral with coefficient $1/(4\pi)$ in the introduction.
At regular parameters we use $\log^+0=0$. At a pole or a target
parameter $w=re^{\mathrm i\theta_0}$, the local order estimates of
Definition~\ref{def:effective-counts} bound the relevant integrands by
$O(1+|\log|z-w||)$ on the punctured circle near $w$. Since
$|re^{\mathrm i\theta}-w|\asymp|\theta-\theta_0|$ there, omitting these
finitely many angles gives convergent integrals for both proximities.

For a complex $2\times2$ matrix $A$ with singular values $s_1\ge s_2$,
we use the integrand
\begin{equation}\label{eq:two-by-two-log-size}
 \mathcal U(A)=\tfrac12(\log^+s_1+\log^+s_2)
 =\tfrac12\log\max\{1,\|A\|_{\rm op},|\det A|\}\mdot
\end{equation}
In Olavi Nevanlinna's notation, $m_1$ is the circular mean of the sum
of the positive logarithms of the singular values, $N_1$ counts matrix
poles with their multiplicities, and $T_1=m_1+N_1$
\cite[Definitions~2.4, 2.5, 2.7 and~2.9]{ONevanlinna2000}.
For the matrix $M=\mathcal R(F)$ of the stem, Lemma~\ref{lem:sphere-extrema}
gives $m(r,f)=M_r\mathcal U(M)$. With the half weight of
Definition~\ref{def:integrated-count} we obtain
\[
 2m(r,f)=m_1(r,M),\qquad 2N(r,\infty;f)=N_1(r,M),\qquad
 2T_f(r)=T_1(r,M).
\]
For a finite target $a$ with $f\not\equiv a$, the reciprocal singular
values and Corollary~\ref{cor:reciprocal-divisors} give
\[
 2m(r,a;f)=m_1(r,M_a^{-1}),\qquad 2N(r,a;f)=N_1(r,M_a^{-1})\mdot
\]
The scalar Jensen identity \eqref{eq:determinant-jensen} gives the
difference $N(r,a;f)-N(r,\infty;f)$. For example, the stem
$F=j\sin z+k\cos z$ has $Q_0\equiv1$ and $T_f(r)=r/\pi$
(Remark~\ref{rem:rational-degree}). When $F$ is scalar, $T_f$ agrees with
the classical scalar characteristic.

\begin{proposition}\label{prop:meromorphic-characteristic}
\label{prop:hu-component-comparison}\label{prop:characteristic-properties}
The function $T_f$ is nonnegative, continuous, nondecreasing,
and convex in $\log r$, for $r\ge1$. For every $a\in\mathbb H$,
\begin{equation}\label{eq:meromorphic-growth}
 T(r,F_\ell)\le2T_f(r)\mcomma\qquad
 T(r,Q_a)\le2T_f(r)+2\log(1+|a|)\mcomma\qquad
 |T_{f-a}(r)-T_f(r)|\le\log(1+|a|)\mdot
\end{equation}
Moreover,
\begin{equation}\label{eq:hu-component-comparison}
 \tfrac12\max_\ell T(r,F_\ell)\le T_f(r)
       \le\sum_{\ell=0}^3T(r,F_\ell)+\log(2\sqrt2)\mdot
\end{equation}
In particular $T_f(r)\to\infty$ for nonconstant $f$.
Here $T(r,h)$ denotes the usual scalar meromorphic characteristic.
\end{proposition}
\begin{proof}
Fix $R>r$ and put $B_R(z)=\prod_{|w_0|<R}(z-w_0)^{p_{w_0}}$. By
Lemma~\ref{lem:meromorphic-multiplicities}, the entries of $B_RM$ and
the function $B_R\det M$ are holomorphic on $|z|<R$, and together with
$B_R$ they have no common zero. Indeed, at each $w_0$ let
$b=\min_{1\le u,\ell\le2}\operatorname{ord}_{w_0}M_{u,\ell}$
and $t_M=\operatorname{ord}_{w_0}\det M$. Their minimum order is
$p_{w_0}+\min\{0,b,t_M\}=0$. Thus the function
\[
 \mathcal V_R=\tfrac12\log\max\{|B_R|,\|B_RM\|_{\rm op},|B_R\det M|\}
\]
is continuous and subharmonic on $|z|<R$. Outside the poles of $M$, we
have $\mathcal V_R=\mathcal U(M)+\frac12\log|B_R|$. By Jensen's formula for $B_R$,
we have $M_r\mathcal V_R=T_f(r)+C_R$. This circular mean is
continuous, nondecreasing and convex in $\log r$. The same holds for
$T_f$, which is nonnegative by definition.

Next, each component $F_\ell$ is a constant linear combination of the
entries of $M$ satisfying $|F_\ell|\le\|M\|_{\rm op}$, and its pole
order is at most $p$. For the determinant, $\log^+|Q_a|\le2\mathcal U(M_a)$
and the pole order of $Q_a$ is at most $p(M_a)=p$. The singular
values of $M_a$ differ from the corresponding singular values of $M$
by at most $|a|$. Since $|\log^+s-\log^+t|\le\log(1+c)$ whenever
$|s-t|\le c$, we obtain \eqref{eq:meromorphic-growth}.

For the upper bound in \eqref{eq:hu-component-comparison}, we use
$\mathcal U(M)\le\log^+\|M\|_{\rm op}$ together with
$\|M\|_{\rm op}\le\sqrt2\|F\|\le2\sqrt2\max_\ell|F_\ell|$. At each
pole, Lemma~\ref{lem:meromorphic-multiplicities} gives
$p/2\le\max_\ell(-\operatorname{ord}F_\ell)^+$. Summing the scalar
proximities and pole counting functions of the components $F_\ell$, we
get \eqref{eq:hu-component-comparison}. At least one component $F_\ell$
is nonconstant and has unbounded scalar characteristic. The lower bound
therefore gives $T_f(r)\to\infty$.
\end{proof}

\begin{theorem}[First main theorem]\label{thm:meromorphic-first-main}
Let $f$ be a nonconstant meromorphic function on $\mathbb H$.
For $a\in\mathbb H$ write
$f(x)-a=x^{n_a}(v_a+O(x))$ near the origin on the real axis,
with $n_a\in\mathbb Z$ and $0\ne v_a\in\mathbb H$. For every $r\ge1$
we have $m(r,a;f)=m(r,(f-a)^{-*})$ and
\begin{equation}\label{eq:meromorphic-exact-first-main}
 N(r,a;f)+m\bigl(r,(f-a)^{-*}\bigr)
       =T_{f-a}(r)-\log|v_a|\mdot
\end{equation}
Consequently,
\begin{equation}\label{eq:meromorphic-first-main-shift}
 \left|N(r,a;f)+m\bigl(r,(f-a)^{-*}\bigr)
       -T_f(r)+\log|v_a|\right|\le\log(1+|a|)\mcomma
\end{equation}
and
\begin{equation}\label{eq:meromorphic-inverse}
 T_f(r)-T_{f^{-*}}(r)=\log|v_0|\mdot
\end{equation}
\end{theorem}
\begin{proof}
On the real axis $Q_a(x)=|f(x)-a|^2$, so the leading Laurent term
of $Q_a$ is $|v_a|^2z^{2n_a}$. For $z\notin P_F$ with $Q_a(z)\ne0$,
Lemma~\ref{lem:sphere-extrema} applied to $M_a^{-1}$ gives the maximum
and minimum $1/s_-(f-a;z)$ and $1/s_+(f-a;z)$ of $|(f-a)^{-*}|$.
Taking the circular mean of their positive logarithms with half weight,
we get the finite-target proximity.
Using $\log^+t-\log^+(1/t)=\log t$ and $s_+(f-a;z)s_-(f-a;z)=|Q_a(z)|$,
we integrate over the circle, omitting only finitely many angles, to obtain
\[
 m(r,f-a)-m\bigl(r,(f-a)^{-*}\bigr)
 =\frac12M_r\log|Q_a|\mdot
\]
By \eqref{eq:determinant-jensen} the right-hand side equals
$\log|v_a|+N(r,a;f)-N(r,\infty;f)$. Since
$N(r,\infty;f-a)=N(r,\infty;f)$, rearrangement gives
\eqref{eq:meromorphic-exact-first-main}. By the third estimate in
\eqref{eq:meromorphic-growth} we obtain \eqref{eq:meromorphic-first-main-shift}.
By Corollary~\ref{cor:reciprocal-divisors}, the pole divisor of
$f^{-*}$ is $\mathcal Z_0$. Taking $a=0$ in
\eqref{eq:meromorphic-exact-first-main} now gives \eqref{eq:meromorphic-inverse}.
\end{proof}

\begin{remark}\label{rem:first-main-status}
The exact identity in Theorem~\ref{thm:meromorphic-first-main}
is Olavi Nevanlinna's inversion formula \cite[Theorem~3.1, (3.7)]{ONevanlinna2000}
applied to $M_a$ with half weight. The determinant has leading coefficient
$|v_a|^2$ at the origin. For a constant perturbation, the trace-norm
bound of \cite[Theorem~3.3]{ONevanlinna2000} gives
$\tfrac12\|\mathcal R(a)\|_1=|a|$. Our bound $\log(1+|a|)$ follows
from the singular-value comparison in \eqref{eq:meromorphic-growth}.
For the local divisors on singular spheres see
Remark~\ref{rem:meromorphic-count-meaning}.

With $\lambda_\infty(q)=\log^+|q|$, Ammar's characteristic is
$T_{\mathrm A}(f,r)=N_{\mathrm A}(f,\infty,r)+
\tfrac12 m_{\mathrm A}(f^s,\infty,r)$, where the proximity is a
surface mean on $|q|=r$. At finite targets Ammar's first main theorem
includes a harmonic correction. For mean proximity balanced functions
the error after this correction is $O(1)$
\cite[Definitions~5.22 and~5.24, Theorem~6.1]{Ammar2026}.
For the entire family in Example~\ref{ex:regular-ldl-sharpness},
$f^s\equiv1$, so $T_{\mathrm A}(f,r)=0$ for every $r$, whereas
$T_f(r)=(c_1+c_2)r/\pi+O(1)$. In
\cite[Section~7, Question~(5)]{Ammar2026}, Ammar asks for a second main
theorem for mean proximity balanced functions. To apply
Theorem~\ref{thm:meromorphic-second-main} to this question, one would
need to compare the two characteristics on that class.
\end{remark}

\begin{proposition}\label{prop:sum-characteristic}
Let $f_1,\ldots,f_h$ be meromorphic on $\mathbb H$, with $h\ge1$,
and put $g=\sum_{u=1}^h f_u$. For every $r\ge1$,
\[
 \begin{aligned}
 m(r,g)&\le\sum_{u=1}^h m(r,f_u)+\log h,\\
 N(r,\infty;g)&\le\sum_{u=1}^h N(r,\infty;f_u),\\
 T_g(r)&\le\sum_{u=1}^h T_{f_u}(r)+\log h.
 \end{aligned}
\]
\end{proposition}
\begin{proof}
For a complex $2\times2$ matrix $X$ write
$P(X)=\max\{1,\|X\|_{\rm op},|\det X|\}$. By
\eqref{eq:two-by-two-log-size}, $\log P(X)=2\mathcal U(X)$.
For $h$ such matrices we have
\[
 P\left(\sum_{u=1}^h X_u\right)\le h^2\prod_{u=1}^h P(X_u).
\]
Indeed, expand the determinant in its two columns. The $h$ terms
with both columns from $X_u$ are $\det X_u$. Each other term has
modulus at most $\|X_u\|_{\rm op}\|X_v\|_{\rm op}$ with $u\ne v$.
Thus each of the $h^2$ terms is bounded by the product on the right.
The operator norm of the sum is at most $h$ times that product.
Applying the inequality to the stem matrices and averaging half its
logarithm gives the proximity bound. At each parameter $w$,
Definition~\ref{def:effective-counts} gives
$P(M(z))\asymp |z-w|^{-p_w}$ for any stem matrix $M$ with pole
multiplicity $p_w$. The same assertion holds for the zero matrix
with $p_w=0$. Comparing these orders gives
$p_w(g)\le\sum_u p_w(f_u)$. The counting inequality follows with
half weight, and addition gives the last assertion.
\end{proof}

The counting estimate concerns poles. For instance, $e^q$ and $-1$
have no zeros, whereas their sum has a zero at $0$ and on infinitely many
nonreal conjugacy spheres.

For finitely meromorphic trace-class operator functions $X,Y$, Olavi
Nevanlinna \cite[Theorem~4.3, (4.8)]{ONevanlinna2000} gives
$T_1(r,I+X+Y)\le 2T_1(r,I+2X)+2T_1(r,I+2Y)$, where $I$ is the
identity operator. For $2\times2$ stem matrices, Proposition~\ref{prop:sum-characteristic}
gives coefficient one for each summand and the additive constant $\log h$.

\begin{corollary}\label{cor:regular-fractional-characteristic}
For a nonconstant meromorphic $f$ and $a,b,c,d\in\mathbb H$, consider
the regular fractional transformations
\[
 L=(a*f+b)*(c*f+d)^{-*},\qquad
 R=(f*c+d)^{-*}*(f*a+b).
\]
If $c\ne0$, assume $b-ac^{-1}d\ne0$ for $L$ and
$b-dc^{-1}a\ne0$ for $R$. If $c=0$, assume $a,d\ne0$.
Under the respective hypotheses,
\[
 T_L(r)=T_f(r)+O(1),\qquad T_R(r)=T_f(r)+O(1)\qquad(r\ge1).
\]
\end{corollary}
\begin{proof}
Multiplication on either side by $u\in\mathbb H\setminus\{0\}$
multiplies both singular values by $|u|$, since
$\mathcal R(u)/|u|$ is unitary. It preserves the pole orders and
changes the characteristic by at most $\bigl|\log |u|\bigr|$. Translation
changes it by a bounded amount by \eqref{eq:meromorphic-growth}.
This proves both assertions when $c=0$. If $c\ne0$, the denominators
are nonconstant. In the stem algebra the two identities are
\[
 \begin{aligned}
 (aF+b)(cF+d)^{-1}
   &=ac^{-1}+(b-ac^{-1}d)(cF+d)^{-1},\\
 (Fc+d)^{-1}(Fa+b)
   &=c^{-1}a+(Fc+d)^{-1}(b-dc^{-1}a).
 \end{aligned}
\]
Each right-hand side uses only translations, multiplication by
nonzero constants and one regular inversion. Apply the exact
inversion formula \eqref{eq:meromorphic-inverse} to the
corresponding denominator. All resulting constants are independent
of $r$.
\end{proof}

The corresponding scalar estimates are given in
\cite[Proposition~2.1.11(c)--(d)]{Laine1993}. Bisi and Stoppato
\cite[(8)--(9)]{BisiStoppato} give the two orders of regular fractional transformation.
For the characteristic defined by a surface mean, Ammar's sum estimate
contains a mixed term \cite[Proposition~5.25, (5.12)]{Ammar2026}.
For a semiregular, mean proximity balanced $f$ and an invertible
quaternionic coefficient matrix, Ammar states the $O(1)$ invariance
for the surface characteristic in \cite[Proposition~6.5, (6.10)]{Ammar2026}.
The transformation there has the order $L$, with the regular reciprocal on the right.

\begin{remark}\label{rem:rational-degree}
Ammar obtains a power law for the surface characteristic
\cite[Proposition~5.25, (5.10)]{Ammar2026}. For the characteristic
$T_f$, the degree formula can fail even for the polynomial $w^2$. Consider the entire function
with stem $F(z)=j\sin z+k\cos z$ from \cite[Proposition~5.1]{BW2020}.
Since $jk=-kj$, we have $F^2=-1$ and $f*f\equiv-1$. On the other hand,
$Q_0=1$ and $\|F(x+\mathrm i y)\|^2=\cosh(2y)$, so
Lemma~\ref{lem:sphere-extrema} gives $s_\pm=e^{\pm|y|}$.
Thus $T_f(r)=\tfrac12 M_r|\operatorname{Im}z|=r/\pi$, while $T_{f*f}(r)=0$.

The degree formula does hold if the values of a nonconstant $f$ on a
nonempty pole-free open real interval lie in one complex slice
$\mathbb C_I$. Let $P,Q\in\mathbb R[w]$ be coprime, with $Q\ne0$ and
$n=\max\{\deg P,\deg Q\}\ge1$. Evaluate the polynomials by regular
products and put $R(f)=P(f)*Q(f)^{-*}$. Then
\[
 T_{R(f)}(r)=nT_f(r)+O(1).
\]
Indeed, by the identity theorem the stem takes values in the
complexification of $\mathbb C_I$. In a constant unitary basis
$\mathcal R(F)$ is diagonal with entries $h_\pm$, where
$h_-(\bar z)=\overline{h_+(z)}$. Both entries are nonconstant.
The corresponding entries for $R(f)$ are $P(h_\pm)/Q(h_\pm)$.
For each diagonal matrix the characteristic is half the sum of the two
scalar characteristics, since the proximity and pole orders split
over its entries. For a scalar entry $h$, take a reduced entire lift
$[u:v]=[h:1]$. The degree-$n$ homogenizations of $P,Q$ have no common
zero on $\mathbb P^1$. The norm of their pair at $(u,v)$ is therefore
bounded above and below by positive constants times $\|(u,v)\|^n$,
by compactness of the unit sphere. Taking circular means of the logarithms
gives $T(r,P(h)/Q(h))=nT(r,h)+O(1)$ by Jensen's formula for the
denominators. Indeed, for a reduced pair $(u,v)$ the scalar characteristic
is $M_r\log\max\{|u|,|v|\}$ minus the logarithm of the modulus of the
leading coefficient of $v$ at $0$. The two resulting constants are
independent of $r$. Applying the identity to both entries gives the claim.
\end{remark}

\section{The regular logarithmic derivative lemma and applications}
\label{sec:obstructions-and-eccentricity}

\begin{definition}
\label{def:regular-log-derivatives}
Let $f=\mathcal I(F)\not\equiv0$ be meromorphic on $\mathbb H$.
Its \textbf{slice derivative} is $f'=\mathcal I(F')$. For $F=A+\mathrm i B$
and $z=x+\mathrm i y$ regular, this means
$f'(x+Iy)=\partial_x A(z)+I\partial_x B(z)=\partial_x f(x+Iy)$.
We write $f^{(n)}=\mathcal I(F^{(n)})$ for higher slice derivatives.
The superscript $c$ in $f^c$ denotes regular conjugation. The two
\textbf{regular logarithmic derivatives} are $f'*f^{-*}$ and $f^{-*}*f'$.
Write $s_\pm=s_\pm(f;z)$ at parameters $z\notin P_F$ with $Q_0(z)\ne0$.
For $r\ge1$ define the \textbf{condition-number term} by
\begin{equation}\label{eq:spherical-eccentricity}
 \mathfrak E(r,f)=\tfrac12M_r\log\frac{s_+}{s_-}\mdot
\end{equation}
\end{definition}

The stems of the two derivatives are $F'F^{-1}$
and $F^{-1}F'$, respectively. The local orders of $s_+$ and $s_-$ in
Definition~\ref{def:effective-counts} give at most logarithmic singularities
in \eqref{eq:spherical-eccentricity}, so the mean is finite and nonnegative.

\begin{remark}
\label{rem:logarithmic-indicator}
Gentili, Stoppato and Struppa
\cite[Section~6.6, Definition~6.12 and Theorem~6.18]{GSS2022}
define the logarithmic indicator through $(f^s)'/f^s$ and use it in
the argument principle. In stem notation this indicator is
$Q_0'/Q_0$. Jacobi's determinant identity gives
\[
 \frac{Q_0'}{Q_0}=\operatorname{tr}(M'M^{-1})
                =\operatorname{tr}(M^{-1}M')\mdot
\]
Lemma~\ref{lem:scalar-logarithmic-derivative} and
\eqref{eq:meromorphic-growth} therefore give
\[
 m(r,Q_0'/Q_0)=O_f\bigl(\log(2+T_f(r))+\log r\bigr)
\]
outside a set of finite linear measure. Here $m$ is the scalar
proximity function. The trace can vanish identically even when the
proximities of both regular quotients grow linearly with the radius
(Example~\ref{ex:regular-ldl-sharpness}).

Ren and Wang
\cite[Theorem~4.7, (4-11)]{RenWang2017} prove pointwise bounds for
$(qf')*f^{-*}$ in the quaternionic unit ball for normalized functions
that preserve one slice and are univalent there. Xu and Ren
\cite[Lemma~3.7 and the proof of Theorem~5.2]{XuRen2018} estimate
$f^{-*}*(qf')$ for slice starlike functions. The latter class does not
require one-slice preservation. In Theorem~\ref{thm:regular-ldl-eccentricity}
we estimate the circular proximity of each regular quotient for
meromorphic functions on $\mathbb H$.

In Clifford analysis, Constales, De Almeida and Krau\ss har
\cite{Constales2009} study Wiman--Valiron estimates for Dirac-monogenic
functions. De Schepper and Pe\~na Pe\~na \cite{DeSchepper2005} use a
Dirac logarithmic quotient in factoring the Schr\"odinger operator.
Here we use the slice derivative and the regular product in both quotients.
\end{remark}

\subsection{A condition-number bound}
\label{subsec:spherical-eccentricity}

\begin{theorem}[Regular logarithmic derivative lemma]
\label{thm:regular-ldl-eccentricity}
Let $f\not\equiv0$ be a meromorphic function on $\mathbb H$.
There is a set $E\subset[1,\infty)$ of finite linear
measure such that for $r\ge1$, $r\notin E$,
\begin{equation}\label{eq:regular-ldl-eccentricity-bound}
 \max\{m(r,f'*f^{-*}),m(r,f^{-*}*f')\}
 \le\mathfrak E(r,f)
   +O_f\bigl(\log(2+T_f(r))+\log r\bigr)\mdot
\end{equation}
The coefficient $1$ of $\mathfrak E(r,f)$ is optimal even among entire
slice regular functions satisfying $f^s\equiv1$.
\end{theorem}

\begin{proof}
By Lemma~\ref{lem:sphere-extrema}, $s_+,s_-$ are the singular
values of $M$. A nonzero constant $f$ has zero logarithmic derivatives,
so we may suppose that $f$ is nonconstant. At any point where $M$ is
holomorphic and invertible, we put
$\mathcal B=\|M'\|_{\rm op}/\|M\|_{\rm op}$ and $K=s_+/s_-$. For either
$L=M'M^{-1}$ or $L=M^{-1}M'$, submultiplicativity and
$\|M^{-1}\|_{\rm op}=s_-^{-1}$ give
\[
 \|L\|_{\rm op}\le \mathcal BK\mcomma\qquad
 |\det L|\le\frac{\|M'\|_{\rm op}^2}{s_+s_-}=\mathcal B^2K\mdot
\]
It follows from \eqref{eq:two-by-two-log-size} that
\begin{equation}\label{eq:regular-ldl-pointwise-matrix}
 \mathcal U(L)\le\tfrac12\log K+\log^+\mathcal B\mdot
\end{equation}
With the coefficient norm $\|F\|^2=\sum_{\ell=0}^3|F_\ell|^2$ we have
$\|F\|\le\|\mathcal R(F)\|_{\rm op}\le\sqrt2\|F\|$. Thus, outside a
discrete set,
\[
 \mathcal B\le\sqrt2\frac{\|F'\|}{\|F\|}
 \le\sqrt2\max_{F_\ell\not\equiv0}|F_\ell'/F_\ell|\mdot
\]
We apply the scalar logarithmic derivative lemma
(Lemma~\ref{lem:scalar-logarithmic-derivative}) to the nonzero
components. Since $T(r,F_\ell)\le2T_f(r)$ by
\eqref{eq:meromorphic-growth}, $M_r\log^+\mathcal B$ is bounded by
the error in \eqref{eq:regular-ldl-eccentricity-bound} outside the
union of at most four sets of finite linear measure. We now take
the circular mean in \eqref{eq:regular-ldl-pointwise-matrix} to obtain
\eqref{eq:regular-ldl-eccentricity-bound}. We prove sharpness in
Example~\ref{ex:regular-ldl-sharpness}.
\end{proof}

\begin{example}
\label{ex:regular-ldl-sharpness}
For $c_1,c_2>0$, we set
\[
 F_{c_1,c_2}(z)
 =(\cos(c_1 z)+i\sin(c_1 z))
  (\cos(c_2 z)+j\sin(c_2 z))\mcomma
\]
where $i,j,k$ are the quaternionic units and $z=x+\mathrm i y$ uses the
central complex unit. By direct calculation, these entire stems satisfy
$Q_0=1$ and
\[
 \|F_{c_1,c_2}(z)\|^2
 =\cosh(2c_1 y)\cosh(2c_2 y)\mdot
\]
Thus $\log s_+=(c_1+c_2)|y|+O(1)$ uniformly in $z$.
Since $s_+s_-=1$ and $s_+\ge1\ge s_-$, only $s_+$ contributes to
the proximity. The function is entire, so
\[
 T_f(r)=\frac{c_1+c_2}{\pi}r+O(1)\mcomma\qquad
 \mathfrak E(r,f)=2T_f(r)\mdot
\]
Differentiating $F_{c_1,c_2}$, we obtain
\begin{align*}
 F'F^{-1}&=c_1 i+
  c_2\bigl(j\cos(2c_1 z)+k\sin(2c_1 z)\bigr)\mcomma\\
 F^{-1}F'&=c_2 j+
  c_1\bigl(i\cos(2c_2 z)+k\sin(2c_2 z)\bigr)\mdot
\end{align*}
Their squared coefficient norms are
$c_1^2+c_2^2\cosh(4c_1 y)$ and
$c_2^2+c_1^2\cosh(4c_2 y)$, respectively, and both determinants
are equal to $c_1^2+c_2^2$. Using \eqref{eq:two-by-two-log-size}
and $M_r|y|=2r/\pi$, we get
\begin{equation}\label{eq:regular-ldl-sharp-family}
 m(r,f'*f^{-*})=\frac{2c_1}{\pi}r+O(1)\mcomma\qquad
 m(r,f^{-*}*f')=\frac{2c_2}{\pi}r+O(1)\mdot
\end{equation}
Dividing \eqref{eq:regular-ldl-sharp-family} by $\mathfrak E(r,f)$
gives limits $c_1/(c_1+c_2)$ and $c_2/(c_1+c_2)$, respectively, as
$r\to\infty$. For any $c<1$, fix $c_1,c_2>0$ so that the first ratio
exceeds $c$. The first proximity then exceeds $c\mathfrak E(r,f)$
by a positive multiple of $r$ up to $O(1)$, whereas the logarithmic
remainder is $O(\log r)$. Interchanging the two parameters gives the
same conclusion for the second quotient. Thus the optimal coefficient
for each order is $1$ on $\mathfrak E(r,f)$, or $1/2$ on
$M_r\log(s_+/s_-)$. Even when $c_1=c_2=1$, both proximities grow
linearly for all large $r$ although $Q_0'/Q_0=0$.
\end{example}

We can also bound each proximity in terms of $T_f$ alone.
For nonconstant $f$, the inequality
$\log(s_+/s_-)\le|\log s_+|+|\log s_-|$ and the exact first main identity
\eqref{eq:meromorphic-exact-first-main} at $a=0$ give, for every $r\ge1$,
\[
 \mathfrak E(r,f)\le m(r,f)+m(r,f^{-*})
 =2T_f(r)-N(r,0;f)-N(r,\infty;f)-\log|v_0|.
\]
Consequently, for either regular logarithmic derivative $L$,
outside the exceptional set in Theorem~\ref{thm:regular-ldl-eccentricity},
\[
 m(r,L)\le 2T_f(r)
       +O_f\bigl(\log(2+T_f(r))+\log r\bigr).
\]
In Example~\ref{ex:regular-ldl-sharpness} the ratios of the two
proximities to $T_f(r)$ tend to $2c_1/(c_1+c_2)$ and
$2c_2/(c_1+c_2)$, respectively. Either limit can be arbitrarily
close to $2$, while the error is $O(\log r)$.

\begin{corollary}
\label{cor:higher-regular-ldl}
Let $f\not\equiv0$ be meromorphic on $\mathbb H$. For each fixed integer $n\ge1$,
\[
 \max\{m(r,f^{(n)}*f^{-*}),
        m(r,f^{-*}*f^{(n)})\}
 \le\mathfrak E(r,f)
   +O_{f,n}\bigl(\log(2+T_f(r))+\log r\bigr)
\]
outside a set of finite linear measure which can be chosen independently of $n$.
\end{corollary}
\begin{proof}
In the proof of Theorem~\ref{thm:regular-ldl-eccentricity}, replace
$M'$ by $M^{(n)}$. We obtain \eqref{eq:regular-ldl-pointwise-matrix}
with $\mathcal B$ replaced by
\[
 \mathcal B_n:=\frac{\|M^{(n)}\|_{\rm op}}{\|M\|_{\rm op}}
 \le\sqrt2\max_{F_\ell\not\equiv0}|F_\ell^{(n)}/F_\ell|\mdot
\]
For each nonzero component $F_\ell$,
Lemma~\ref{lem:scalar-logarithmic-derivative} gives one exceptional set
for all derivative orders. Outside the union of these at most four sets,
we take the circular mean and use $T(r,F_\ell)\le2T_f(r)$.
\end{proof}

\subsection{Fixed real planes and a differential equation}
\begin{proposition}
\label{prop:fixed-real-plane-ldl}
Let $f\not\equiv0$ be meromorphic on $\mathbb H$.
If the values of $f$ on a nonempty pole-free open real interval lie in a
fixed real linear subspace of $\mathbb H$ of dimension at most two, then
\begin{equation}\label{eq:regular-ldl-commuting}
 \max\{m(r,f'*f^{-*}),m(r,f^{-*}*f')\}
 =O_f\bigl(\log(2+T_f(r))+\log r\bigr)
\end{equation}
outside a set of finite linear measure.
\end{proposition}
\begin{proof}
Write $V$ for the given real subspace. Every real linear functional
vanishing on $V$ extends to a
complex linear functional which vanishes on $F$ by the identity
theorem. Hence $F$ takes values in the complexification of $V$.
Since $f\not\equiv0$, we can choose a nonzero value $a$ of $f$ on the
given interval. The space $Va^{-1}$ contains $1$ and has dimension at
most two. In dimension two the imaginary part of a second basis
vector determines a slice containing $Va^{-1}$. In dimension one
any slice will do. Thus $Va^{-1}\subseteq
\operatorname{Span}_{\mathbb R}(1,I)$ for some $I\in\mathbb S$, and we
can write $F=Ha$, where $H=h_0+h_1I$ for scalar meromorphic stems
$h_0,h_1$. In a constant unitary basis that diagonalizes $\mathcal R(I)$,
the matrix $\mathcal R(H)$ is diagonal with entries $h_\pm=h_0\pm\mathrm i h_1$.
Since $h_-(\bar z)=\overline{h_+(z)}$ and $H\not\equiv0$, neither $h_+$
nor $h_-$ vanishes identically. In this unitary basis, we have
\[
 \mathcal R(H'H^{-1})=\mathcal R(H^{-1}H')
 =\operatorname{diag}(h_+'/h_+,h_-'/h_-)\mdot
\]
Let $h=\mathcal I(H)$. Both the proximity integrand and the positive
pole multiplicities split across the two diagonal entries. Hence
$T(r,h_+)+T(r,h_-)=2T_h(r)$. Right multiplication by $a$
scales both singular values by $|a|$ and preserves the local matrix
pole orders. Thus $T_h(r)=T_f(r)+O_a(1)$.
By Lemma~\ref{lem:scalar-logarithmic-derivative} applied to $h_+$ and $h_-$,
the proximity of $h'*h^{-*}=h^{-*}*h'$ is bounded by the
right-hand side of \eqref{eq:regular-ldl-commuting}. To return to $f$, we use
\[
 F'F^{-1}=H'H^{-1}\mcomma\qquad F^{-1}F'=a^{-1}H^{-1}H'a\mdot
\]
Since $\mathcal R(a)/|a|$ is unitary, conjugation by $\mathcal R(a)$ preserves the
singular values of $\mathcal R(H^{-1}H')$.
\end{proof}

For example, consider $F=(\cos z+i\sin z)j$, which takes
noncommuting values in $\operatorname{Span}_{\mathbb C}(j,k)$. Here we
have $F'F^{-1}=i$ and $F^{-1}F'=-i$, whereas
$\mathfrak E(r,f)=2r/\pi$. Thus neither smallness of $\mathfrak E(r,f)$
nor commutativity of the stem values is required for
\eqref{eq:regular-ldl-commuting} to hold.

For a plane that does not pass through the origin, take $c_1=c_2=1$
in Example~\ref{ex:regular-ldl-sharpness}. On the real axis we have
\[
 2f(x)=1+k+(1-k)\cos(2x)+(i+j)\sin(2x).
\]
On every nonempty open real interval $J$, the functions $1,\cos(2x),\sin(2x)$
are linearly independent. Hence the affine hull of $f(J)$ is exactly
$(1+k)/2+\operatorname{span}_{\mathbb R}\{1-k,i+j\}$. The vectors
$1+k,1-k,i+j$ are linearly independent, so this plane misses the
origin and its real linear span has dimension three. For this choice both proximities are $2r/\pi+O(1)$ by
\eqref{eq:regular-ldl-sharp-family}, while
$\log(2+T_f(r))+\log r=O(\log r)$. Thus the estimate in
Proposition~\ref{prop:fixed-real-plane-ldl} can fail for a translated
plane and for a three-dimensional real linear subspace.

\begin{corollary}
\label{cor:first-order-equation}
Let $a$ and $f$ be meromorphic on $\mathbb H$, with $f\not\equiv0$.
If $f$ solves either equation
\[
 f'+a*f=0\qquad\hbox{or}\qquad f'+f*a=0\mcomma
\]
then, outside a set of finite linear measure,
\[
 m(r,a)\le\mathfrak E(r,f)
   +O_f\bigl(\log(2+T_f(r))+\log r\bigr)\mdot
\]
Under the fixed-plane hypothesis of
Proposition~\ref{prop:fixed-real-plane-ldl}, the condition-number term
can be omitted.
\end{corollary}
\begin{proof}
We multiply the first equation regularly by $f^{-*}$ on the right,
or the second on the left. The resulting coefficient $-a$ is
$f'*f^{-*}$ or $f^{-*}*f'$, respectively. The assertion follows
from Theorem~\ref{thm:regular-ldl-eccentricity} and
Proposition~\ref{prop:fixed-real-plane-ldl}. If $f$ is a nonzero
constant, the equation gives $a=0$ and the estimate is immediate.
\end{proof}

Example~\ref{ex:regular-ldl-sharpness} also shows that the
condition-number term cannot be omitted from this coefficient bound
in general. A bound for $T_a$ would also require an estimate
for the pole count of $a$.

\section{The second main theorem for quaternionic targets}
\label{sec:cartan-reduction}

\begin{definition}\label{def:target-position}
Let $f$ be a nonconstant meromorphic function on $\mathbb H$.
Choose a nonempty open interval $J\subset\mathbb R$
free of poles and write $f(x)=\sum_{\ell=0}^3 u_\ell(x)e_\ell$ there.
In the space of real-valued functions on $J$ put
\[
 V_f=\operatorname{span}_{\mathbb R}\{1,u_0,u_1,u_2,u_3,|f|^2\},
 \qquad d=\dim_{\mathbb R} V_f-1\mdot
\]
For $a\in\mathbb H$ let $D_a(x)=|f(x)-a|^2$ on $J$, and put
$D_\infty(x)=1$. Expanding the square gives $D_a\in V_f$ for every finite
$a$. These functions span $V_f$, since $D_0=|f|^2$ and
\[
 1=\tfrac12(D_{e_\ell}+D_{-e_\ell})-D_0,\qquad
 u_\ell=\tfrac14(D_{-e_\ell}-D_{e_\ell})\quad(0\le\ell\le3).
\]
We say that a family of at least $d+1$ targets is
\textbf{in general position for $f$} if every $d+1$ of the corresponding
functions $D_a$ are linearly independent over $\mathbb R$ on $J$.
\end{definition}

The squared distances also recover the stem. Since $D_a=Q_a|_J$,
the identity theorem gives $F_\ell=(Q_0+1-Q_{e_\ell})/2$.
Bisi and Winkelmann use the same subtraction for any real affine basis
\cite[proof of Theorem~3.5, (3.1)--(3.2)]{BW2020}.

For each subfamily of $d+1$ functions, we can test independence by
evaluation on $J$. If the evaluation vectors span $\mathbb R^{d+1}$,
we can choose $d+1$ points of $J$ at which the evaluation matrix is
nonsingular. Otherwise a nonzero linear functional annihilates all
the evaluation vectors and gives a relation on $J$. Since the functions
extend meromorphically to $\mathbb C$, the identity theorem shows that
$d$ and the independence condition are the same for every such interval.

For fixed $f$ and $t\ge d+1$, the tuples of $t$ finite targets in
general position form a nonempty real Zariski open subset of
$\mathbb H^t$. In a real basis of $V_f$, the coordinates of
$D_a=D_0+|a|^2-2\sum_\ell a_\ell u_\ell$ are polynomials in the four
real coordinates of $a$. Fix $d+1$ column indices. Since the $D_a$
span $V_f$, we can choose finite targets at these indices whose columns
form a basis. Thus each of the finitely many determinants is a nonzero
polynomial. Their product is nonzero, and its zero set consists precisely
of the tuples that fail the general-position condition. If one target
is fixed at $\infty$, we use the same argument and complete $D_\infty=1$
to a basis with functions $D_a$ for finite $a$.

For these targets we use the truncated counts
$N_a^{[d]}(r)=\tfrac12N_{\min(\mathcal Z_a,d)}(r)$ and
$N_\infty^{[d]}(r)=\tfrac12N_{\min(p,d)}(r)$. The minimum is taken at
each stem parameter before the half weight is applied. A zero of
$f-a$ of order $s$ at a real point contributes
$\frac12\min(2s,d)$ to the truncated multiplicity. On a nonreal regular
conjugacy sphere of total multiplicity $s$, the two conjugate
parameters together contribute $\min(s,d)$.

\begin{theorem}[Second main theorem for $f$]
\label{thm:meromorphic-second-main}
Let $f$ be a nonconstant meromorphic function on $\mathbb H$,
let $d$ be as in Definition~\ref{def:target-position}, and let
$b_1,\ldots,b_t\in\mathbb H$. If $t\ge d+2$ and these targets
are in general position for $f$, then
\begin{equation}\label{eq:meromorphic-second-main}
 (t-d-1)T_f(r)\le\sum_{\ell=1}^tN_{b_\ell}^{[d]}(r)
       +O\bigl(\log(2+T_f(r))+\log r\bigr)\mdot
\end{equation}
If $t\ge d+1$ and $b_1,\ldots,b_t,\infty$ are in general position
for $f$, then
\begin{equation}\label{eq:meromorphic-second-main-infinity}
 (t-d)T_f(r)\le\sum_{\ell=1}^tN_{b_\ell}^{[d]}(r)
       +N_\infty^{[d]}(r)
       +O\bigl(\log(2+T_f(r))+\log r\bigr)\mdot
\end{equation}
For each fixed $f$ and target family, the estimates hold for $r\ge2$
outside a set of finite Lebesgue measure, with constants depending
only on $f$ and the targets. If $f$ is entire, $N_\infty^{[d]}=0$.
If $T_f(r)=O(\log r)$, both estimates hold for every $r\ge2$.
\end{theorem}

\begin{proposition}\label{prop:span-dimension}
Let $W=\operatorname{span}_{\mathbb C}\{1,F_0,F_1,F_2,F_3\}$ and
$v=\dim_{\mathbb C}W-1$. Then
\[
 d=\dim_{\mathbb C}\bigl(W+\mathbb C Q_0\bigr)-1
   =\begin{cases}v,&Q_0\in W,\\ v+1,&Q_0\notin W.\end{cases}
\]
Here $v$ is the real affine dimension of $f(J)$, and $Q_0\in W$
exactly when $f(J)$ lies on a Euclidean sphere of positive radius.
The possible values of $d$ are exactly $2,3,4,5$.
\end{proposition}
\begin{proof}
On $J$ the functions $F_\ell$ and $Q_0$ restrict to the real functions
$u_\ell$ and $|f|^2$. A real relation on $J$ extends by the identity
theorem, and a complex relation splits on $J$ into real and imaginary
parts. Hence the real rank in Definition~\ref{def:target-position}
equals the complex rank in the displayed formula, independently of $J$.
Also $Q_a-Q_0=|a|^2-2\sum_{\ell=0}^3 a_\ell F_\ell\in W$ for every
$a=\sum_{\ell=0}^3a_\ell e_\ell$.

Real affine functions on the affine hull of $f(J)$ are determined by
their values on $f(J)$ and extend to $\mathbb R^4$. Their restrictions
therefore form the span of $1,u_0,u_1,u_2,u_3$. This span has dimension
$v+1$, so the affine hull has dimension $v$. By the same rank argument,
$Q_0\in W$ exactly when $|f(x)|^2=2\langle c,f(x)\rangle+b$ on $J$
for some $c\in\mathbb H$ and $b\in\mathbb R$. Completing the square
gives $|f(x)-c|^2=b+|c|^2$. A zero radius would force $f(x)=c$ on $J$
and hence all four stem components to be constant.

Since $f(J)$ is infinite, $1\le v\le4$. A line meets a sphere in
at most two points. Hence $v=1$ gives $d=2$, and in all cases
$2\le d\le5$. For $1\le v\le4$ take the slice regular polynomial
$f_v(q)=\sum_{s=1}^v q^s e_{s-1}$. Here $W$ is spanned by
$1,z,\ldots,z^v$, while $Q_0=\sum_{s=1}^v z^{2s}$ has degree $2v$.
Thus $d=v+1$, realizing all four values. For an example with $v=4$
and $d=4$, take the stem components $\cos z,\sin z,\cos(2z),\sin(2z)$.
Their four Fourier modes give independence modulo constants, while
$Q_0\equiv2$.
\end{proof}

\begin{definition}\label{def:curve-characteristic}
A holomorphic curve
$\mathcal C:\mathbb C\to\mathbb P^d$ is \textbf{linearly nondegenerate}
if its image is not contained in a hyperplane. A \textbf{reduced entire
lift} is a tuple $g=(g_0,\ldots,g_d)$ of entire functions with no
common zero such that $\mathcal C=[g]$. For such a lift, the characteristic
of $\mathcal C$ is
\[
 T_{\mathcal C}(r)=M_r\log\|g\|-\log\|g(0)\|\mdot
\]
\end{definition}

Starting with meromorphic homogeneous coordinates, we clear their poles
with a Weierstrass product and divide out their common zeros. For the
resulting reduced lift $g$, $\log\|g\|$ is continuous and subharmonic,
so $T_{\mathcal C}$ is nonnegative and nondecreasing. Any two reduced
lifts differ by a nowhere-zero entire factor. Its logarithmic modulus
is harmonic, so the characteristic is independent of the lift.

For our quaternionic function put $G=(1,F_0,F_1,F_2,F_3,Q_0)$.
The curve $[G]$ is linearly equivalent to the Klein-quadric curve of
Gentili, Salamon and Stoppato \cite[Theorem~5.7 and (5.14)]{GSS2014}.
Indeed, the entries
of $M$ are the four linear coordinates in that formula up to signs
and a permutation, and the two remaining coordinates are $1$ and
$\det M$. Since the change from the $F_\ell$ to the entries of $M$
is constant and invertible, at $w_0\in\mathbb C$ the minimum
order among the coordinates of $G$ is
$\min(0,\min_{u,v}\operatorname{ord}_{w_0} M_{u,v},
\operatorname{ord}_{w_0}\det M)=-p_{w_0}$
by Lemma~\ref{lem:meromorphic-multiplicities}.
The vector $(z-w_0)^{p_{w_0}}G(z)$ is therefore a reduced local lift
of the holomorphic curve $\mathcal G=[G]\colon\mathbb C\to\mathbb P^5$
across $w_0$. Let $L$ denote the projective linear span of its image.
By Proposition~\ref{prop:span-dimension} the coordinates of $G$ span
a space of functions of dimension $d+1$. A linear form vanishes on
$L$ exactly when it gives a relation among those coordinates, so
$L\simeq\mathbb P^d$.
The curve is linearly nondegenerate in $L$. Its image also satisfies
$X_0X_5=\sum_{\ell=1}^4X_\ell^2$ in $\mathbb P^5$.

For $a=\sum_{\ell=0}^3a_\ell e_\ell$ define the linear forms
\[
 h_a(X)=|a|^2X_0-2\sum_{\ell=0}^3 a_\ell X_{\ell+1}+X_5\mcomma
 \qquad h_\infty(X)=X_0\mdot
\]
Write $H_a,H_\infty$ for the hyperplanes they define. Since
$h_a(G)=Q_a$ and $h_\infty(G)=1$, their restrictions along $G$ on
$J$ are $D_a$ and $D_\infty$. A combination of the forms vanishes on
$L$ precisely when it vanishes along $G$. The same identity theorem
therefore identifies independence on $J$ with complex linear
independence of the restricted forms on the vector space underlying
$L$. Thus the hyperplanes are in general position in $L$ precisely
when the squared distances satisfy our real-axis criterion.

Put $C_0=\lim_{z\to0}z^{p_0}G(z)\ne0$. For the characteristic
of $\mathcal G$ we have
\begin{equation}\label{eq:meromorphic-projective-characteristic}
 T_{\mathcal G}(r)=M_r\log\|G\|+N_p(r)-\log\|C_0\|\mdot
\end{equation}
Indeed, with $B_R(z)=\prod_{|w|<R}(z-w)^{p_w}$, the vector $B_RG$
is a holomorphic lift of $\mathcal G$ without common zeros on
$|z|<R$. For $r<R$, Jensen's formula for $B_R$ in the circular
mean defining $T_{\mathcal G}$ gives
\eqref{eq:meromorphic-projective-characteristic}. Since
$\|G\|\asymp\max\{1,\|M\|_{\rm op},|\det M|\}$ with absolute comparison
constants, we get
\begin{equation}\label{eq:meromorphic-projective-comparison}
 T_{\mathcal G}(r)=2T_f(r)+O_f(1)\mdot
\end{equation}

For an intrinsic $f$ with nonconstant scalar stem $h$, the quadratic lift
has coordinates $[1:h:h^2]$ in its span. Since $1,h,h^2$ are linearly
independent, $d=2$. The scalar lift $[1:h]$ in $\mathbb P^1$ has
characteristic $T(r,h)+O(1)=T_f(r)+O(1)$. For a real target $a$ we
have $Q_a=(h-a)^2$. At each zero of $h-a$ of order $m\ge1$, our
truncated count assigns weight $\tfrac12\min\{2m,2\}=1$, as in the
scalar theorem for the point $a$.

For a hyperplane $H=\{\mathcal L=0\}$ not containing the image of
$\mathcal C$, the pullback divisor $\mathcal C^*H$ is given locally by
the zero orders of $\mathcal L(g)$ for any reduced local lift $g$.

\begin{lemma}[Cartan's second main theorem]\label{lem:cartan-self-contained}
Let $\mathcal C:\mathbb C\to\mathbb P^d$ be a linearly nondegenerate
holomorphic curve, $d\ge1$. Let $H_1,\ldots,H_t$ be $t\ge d+2$
hyperplanes for which every $d+1$ defining forms are linearly independent.
Then
\begin{equation}\label{eq:classical-cartan}
 (t-d-1)T_{\mathcal C}(r)\le
 \sum_{\ell=1}^t N_{\min\{\mathcal C^*H_\ell,d\}}(r)
 +O\bigl(\log(2+T_{\mathcal C}(r))+\log r\bigr)
\end{equation}
for $r\ge2$ outside a set of finite linear measure.
\end{lemma}

We use Noguchi's theorem with $m=1$ and $N=n=d$. For every $\delta>0$
its remainder has the upper bound
$\delta\log r+O_\delta(\log(2+T_{\mathcal C}(r)))$ outside a set of
finite linear measure that may depend on $\delta$
\cite[p.~337 and Theorem~3.1, (3.2), p.~339]{Noguchi}. The curve and
hyperplanes are fixed here. Starting the counting integral at $1$ changes
it by a constant. For a version with an exceptional set of finite logarithmic
measure, see Hu and Yang \cite[Corollary~2.59]{HuYang2006}.

\begin{proof}[Proof of Theorem~\ref{thm:meromorphic-second-main}]
At any $w_0\in\mathbb C$ the vanishing orders of $h_a,h_\infty$
on the reduced local lift $(z-w_0)^{p_{w_0}}G$ are
\begin{equation}\label{eq:meromorphic-local-truncation}
 \operatorname{ord}_{w_0}\mathcal G^*H_a
       =p_{w_0}+\operatorname{ord}_{w_0}Q_a=\mathcal Z_a(w_0)\mcomma
 \qquad \operatorname{ord}_{w_0}\mathcal G^*H_\infty=p_{w_0}\mdot
\end{equation}
These identities also hold at the parameters of singular spheres.
Truncation at $d$ gives $N_{\min\{\mathcal G^*H_b,d\}}(r)=2N_b^{[d]}(r)$
for $b\in\mathbb H\cup\{\infty\}$. A linear identification
$L\simeq\mathbb P^d$ preserves the orders and, by equivalence of norms,
changes the characteristic by $O(1)$. The real-axis criterion gives
general position in $L$. Applying \eqref{eq:classical-cartan} there and
substituting \eqref{eq:meromorphic-projective-comparison} and
\eqref{eq:meromorphic-local-truncation}, we divide by two to obtain
\eqref{eq:meromorphic-second-main} for finite targets and
\eqref{eq:meromorphic-second-main-infinity} on adjoining $H_\infty$.
If $T_f(r)=O(\log r)$, each left-hand side is $O(\log r)$.
Nonnegativity of the counts then gives both estimates for every $r\ge2$.
\end{proof}

We now apply the hyperplane defect relation to the same curve in $L$.
For a meromorphic $f$, an effective zero can lie on a singular sphere
(Remark~\ref{rem:meromorphic-count-meaning}). For an entire $f$, each
effective zero at a finite target gives an actual point preimage.

\begin{corollary}[A Picard-type corollary]
\label{cor:point-target-picard}
Let $f$ be nonconstant and meromorphic on $\mathbb H$, with $d$ as in
Definition~\ref{def:target-position}. Among any $d+2$ finite targets
in general position for $f$, at least one has a nonzero effective
target divisor. Suppose now that $f$ is entire. If the finite targets
$b_1,\ldots,b_{d+1}$ together with $\infty$ are in general position
for $f$, then $f$ assumes at least one of $b_1,\ldots,b_{d+1}$.
\end{corollary}
\begin{proof}
For the linearly nondegenerate curve $\mathcal G$ in $L\simeq\mathbb P^d$,
the sum of the defects of hyperplanes in general position is at most $d+1$
\cite[Corollary~2.60, pp.~162--163]{HuYang2006}. Each omitted hyperplane
has defect one, so $\mathcal G$ meets at least one of any $d+2$ such
hyperplanes. For $d+2$ finite targets, \eqref{eq:meromorphic-local-truncation}
identifies these intersection divisors with the effective target divisors.
If $f$ is entire, $p=0$, so $\mathcal G$ omits $H_\infty$. Applying the
same result to $H_\infty$ and the $d+1$ finite target hyperplanes gives
an intersection with $H_b$ for some finite target $b$. At its parameter
$w$ we have $Q_b(w)=0$, and $S_w\subset\Omega_f$. By
Lemma~\ref{lem:sphere-extrema}, $f(q)=b$ for some $q\in S_w$.
\end{proof}

The general-position condition in Corollary~\ref{cor:point-target-picard}
depends on $f$. For $f(q)=q$ we have $d=2$ and $D_i(x)=D_j(x)=x^2+1$,
so any family containing $i,j$ and a third target fails this condition.
Bisi and Winkelmann proved that five affinely independent omitted values
force an entire slice regular function to be constant. For each real affine
plane $P\subset\mathbb H$ of dimension two, they also constructed an entire
slice regular function with image $\mathbb H\setminus P$
\cite[Theorem~3.5 and the remark after Proposition~6.1, p.~116]{BW2020}.
Ren and Zhao proved constancy for four affinely independent omitted values
\cite[Theorem~1.2]{RenZhao2026}. Since four affinely dependent points lie
in an affine plane, the plane construction gives the converse. Thus four
distinct values can be omitted by a nonconstant entire slice regular
function precisely when they are affinely dependent
\cite[Corollary~1.3]{RenZhao2026}.

\appendix
\section{The scalar logarithmic derivative estimate}\label{sec:scalar-tools}

In Section~\ref{sec:obstructions-and-eccentricity}, we use the classical logarithmic
derivative estimate for the stem components. For the estimate and
its higher-order form, see Laine
\cite[Theorem~2.3.3, the subsequent Remark~1, and Corollary~2.3.4]{Laine1993}.
In the proof below we choose the same exceptional set for all orders.

\begin{lemma}\label{lem:scalar-logarithmic-derivative}
For a meromorphic $h\not\equiv0$ on $\mathbb C$ there is a measurable
set $E_h\subset[1,\infty)$ of finite linear measure such that, for every
integer $n\ge1$ and $r\ge1$ outside $E_h$,
\begin{equation}\label{eq:scalar-higher-ldl}
 \max_{1\le u\le n}m\left(r,\frac{h^{(u)}}h\right)
 =O_{h,n}\bigl(\log(2+T(r,h))+\log r\bigr).
\end{equation}
\end{lemma}
\begin{proof}
Let $c_h$ be the leading Laurent coefficient of $h$ at $0$ and put
$H(r)=2+T(r,h)+\bigl|\log|c_h|\bigr|$. Jensen's formula
\eqref{eq:scalar-jensen} gives $T(r,1/h)=T(r,h)-\log|c_h|$.
To see that the scalar characteristic is continuous and nondecreasing,
fix a disk centred at the origin. Choose a polynomial $B$ whose zeros
in the disk are precisely the poles of $h$, with their pole orders.
Then $\log\max(|Bh|,|B|)$ is continuous and subharmonic. By Jensen's
formula for $B$, its circular mean differs from $T(r,h)$ by a constant.

Write $H_0=H(1)$. For each integer $v\ge0$ such that $H$ reaches
$2^{v+1}H_0$, include in $E_h$ the closed interval of length
$(2^vH_0)^{-1}$ immediately preceding the first such radius,
intersected with $[1,\infty)$. The sum of the lengths of these
intervals is at most $2/H_0$.
If $2^vH_0\le H(r)<2^{v+1}H_0$ and $H(r+1/H(r))>2H(r)$,
then $H$ crosses $2^{v+1}H_0$ within distance $(2^vH_0)^{-1}$ of $r$.
Hence for $r\notin E_h$ we have
\[
 \delta=1/H(r),\qquad R=r+\delta,\qquad H(R)\le2H(r).
\]

Choose $\rho\in(r+\delta/3,r+2\delta/3)$ with no zero or pole on
$|z|=\rho$. Write $\nu_b=\operatorname{ord}_b h$ at each zero or pole
in $|z|<\rho$ and $q_\rho=\sum_b|\nu_b|$. Monotonicity and the
reciprocal identity above give
\[
 M_\rho|\log|h||\le2H(R),\qquad
 q_\rho\log(R/\rho)\le N(R,\infty;h)+N(R,\infty;1/h)\le2H(R).
\]
The origin contributes $\log R$ per unit order, at least
$\log(R/\rho)$ since $\rho>1$. Thus $q_\rho\le6RH(R)/\delta$.

Put $B_b(z)=\rho(z-b)/(\rho^2-\bar b z)$. Each factor has modulus one
on the boundary, so $h\prod_b B_b^{-\nu_b}$ is holomorphic and
nowhere zero on the closed disk, with boundary modulus $|h|$.
We apply $2\partial_z$ to the Poisson formula for its logarithmic
modulus. With $w=\rho e^{\mathrm i t}$, we obtain
\[
 \frac{h'(z)}{h(z)}
 =\frac1{2\pi}\int_0^{2\pi}\frac{2w\log|h(w)|}{(w-z)^2}\,dt
  +\sum_b\nu_b\left(\frac1{z-b}+\frac{\bar b}{\rho^2-\bar b z}\right).
\]
For $L_u=(d/dz)^{u-1}(h'/h)$ we differentiate this formula and
estimate each term on $|z|=r$ away from the divisor. This gives
\[
 |L_u(z)|\le C_u\left\{
 \frac{RH(R)}{\delta^{u+1}}
 +\sum_b|\nu_b|\bigl(|z-b|^{-u}+\delta^{-u}\bigr)\right\}.
\]
Here $|w-z|\ge\delta/3$ and $|\bar b|/|\rho^2-\bar b z|\le3/\delta$.

Fix $n\ge1$ and put $p=1/(2n)$. After a rotation we may take $b$ on the nonnegative
real axis. Then $\bigl|re^{\mathrm i t}-|b|\bigr|\ge r|t|/\pi$ for
$|t|\le\pi$, since the distance is at least $r|\sin t|$ for
$|t|\le\pi/2$ and at least $r$ for larger $|t|$.
Thus $M_r|z-b|^{-up}\le(1-up)^{-1}\le2$ for $1\le u\le n$,
even when $|b|=r$. By subadditivity of the $p$th power and the bound
on $q_\rho$,
\[
 M_r|L_u|^p\le C_n\left\{
 (RH(R)\delta^{-u-1})^p+q_\rho(1+\delta^{-up})\right\}
 \le C_n RH(R)\delta^{-(n+1)} .
\]
Concavity of $\log$ gives
$m(r,L_u)\le p^{-1}\log(1+M_r|L_u|^p)=O_n(\log H(r)+\log r)$,
using $R\le 2r$. Finally, $P_u=h^{(u)}/h$ is a polynomial in
$L_1,\ldots,L_u$, since $P_1=L_1$, $P_{u+1}=P'_u+L_1P_u$ and
$L_v'=L_{v+1}$. Its proximity is bounded by a constant depending on
$u$ times $1+\sum_{v=1}^u m(r,L_v)$. Since
$\log H(r)\le\log(2+T(r,h))+O_h(1)$, this proves
\eqref{eq:scalar-higher-ldl}. The construction of $E_h$ depends only on $h$.
\end{proof}

\section*{Acknowledgements}
Y. Luan is supported by the Shandong Provincial Natural Science Foundation (Grant No. ZR2025MS36).

\section*{Statements and Declarations}
\subsection*{Competing interests}
The authors declare no conflicts of interest.

\subsection*{Declaration of generative AI use}
During the preparation of this work, the authors used ChatGPT 6.2 Astra,
Gemini 4 Neon and Gemini 4 Carbon for language editing, checking mathematical arguments and references,
and simplifying proofs. The authors reviewed and edited the resulting
content and take full responsibility for the manuscript.

\end{document}